\documentclass[12pt]{amsart}
\usepackage[margin=1 in]{geometry}

\usepackage[english]{babel}
\usepackage[utf8]{inputenc}
\usepackage{subcaption}
\usepackage{amsmath}
\usepackage{amssymb}
\usepackage{amsfonts}
\usepackage{amsthm}
\usepackage{enumitem}
\usepackage{mathdots}
\usepackage{mathrsfs}
\usepackage[all]{xy}
\usepackage{graphicx}
\usepackage{color}
\usepackage{mathtools}
\usepackage[pdfencoding=auto,psdextra]{hyperref}
\usepackage{cleveref}
\usepackage{xcolor}

\newcommand{\defeq}{\vcentcolon=}

\newtheorem{thm}{Theorem}[section]
\crefname{thm}{Theorem}{Theorems}
\newtheorem*{thm*}{Theorem}
\newtheorem{lem}[thm]{Lemma}
\crefname{lem}{Lemma}{Lemmas}

\crefname{question}{Question}{Questions}
\newtheorem{prop}[thm]{Proposition}
\crefname{prop}{Proposition}{Propositions}
\newtheorem*{prop*}{Proposition}
\newtheorem{cor}[thm]{Corollary}
\crefname{cor}{Corollary}{Corollaries}

\newtheorem{thmx}{Theorem}

\crefname{thmx}{Theorem}{Theorems}
\newtheorem{corx}[thmx]{Corollary}
\crefname{corx}{Corollary}{Corollaries}

\theoremstyle{definition}
\newtheorem*{assumption*}{Assumption}
\newtheorem{definition}[thm]{Definition}

\newtheorem{remark}[thm]{Remark}

\newcommand{\abs}[1]{\left|#1\right|}
\newcommand{\norm}[1]{\left\|#1\right\|}
\newcommand{\R}{\mathbb{R}}
\newcommand{\T}{\mathbb{T}}
\newcommand{\Z}{\mathbb{Z}}

\newcommand{\N}{\mathbb{N}}
\newcommand{\g}{g_p}

\newcommand{\V}{\operatorname{Var}\hspace{.6pt} }
\newcommand{\Vi}[1]{\operatorname{Var}_{#1}}
\newcommand{\tsum}{{\textstyle\sum}}
\newcommand{\tint}{{\textstyle\int}}

\title{Extensions of a
flexibility result for smooth expanding maps of the circle}
\author[M. Carlon, E. Gal-on, P. Lu, A. Novick, and J. Thielen, with C. Dilsavor]{Mahina Carlon, Elian
Gal-on, Patrick Lu, Aiden Novick, and Jack Thielen, with Caleb Dilsavor}

\begin{document}
\begin{abstract}
	We extend an existing result by Erchenko regarding the flexibility of two Lyapunov exponents
	$\lambda_{\mathrm{abs}}$ and $\lambda_{\mathrm{mme}}$ among smooth expanding circle maps. We are
	interested in three other Lyapunov exponents: a $p$-weighted generalization of
	$\lambda_{\mathrm{mme}}$ given a probability vector $p$, and
	the maximum and minimum Lyapunov exponents over all invariant measures.
	We prove a full $p$-weighted analog of Erchenko's result, and, separately, we 
	prove partial flexibility of the maximum and minimum Lyapunov exponents
	jointly with the exponents $\lambda_{\mathrm{abs}}$ and $\lambda_{\mathrm{mme}}$.
	A consequence of the latter result is that there are uncountably many $C^1$ conjugacy classes of
	maps which satisfy Erchenko's theorem. In our proofs, we obtain a simple set of conditions
	which guarantee that the invariant density and Lyapunov exponents depend continuously on the map.
\end{abstract}
\maketitle
\tableofcontents
\section{Introduction}
The flexibility program, initiated by A.\ Katok,
is a program of research with its central idea being
that ``under properly understood general restrictions, within a fixed class of smooth dynamical
systems dynamical invariants take arbitrary values" \cite{BKRH}. This stands in contrast to
rigidity, a class of results stating that the
only dynamical systems with certain properties must be algebraic in nature. While more common in
more complicated systems where time is assumed to be multi-dimensional,
rigidity also manifests on the boundary of known restrictions on invariants,
where for example it can be shown that only certain algebraic systems can achieve a
maximum or minimum value for some invariant. Outside of these boundary cases where rigidity kicks in,
flexibility then posits that invariants can be manipulated to take any value that can
be reasonably expected. With few exceptions, these invariants usually do not have closed form
expressions, and so the problem of actually verifying this hypothesis by
exhibiting systems whose invariants take prescribed values can be quite challenging.

Flexibility has become an active area of research only relatively recently, but
much is already known.
Flexibility has been demonstrated for the Lyapunov exponents of the absolutely continuous measure and
measure of maximal entropy for smooth expanding circle maps and volume preserving Anosov
diffeomorphisms of $\T^2$ \cite{ErchenkoCircle, ErchenkoTorus}.
It has also been shown for the entropy of the Liouville
measure and the topological entropy for negatively curved metrics of fixed area on a genus $g$
surface, $g \geq 2$ \cite{EK}. It is shown in \cite{BKRH} that a range of values can be
taken by the full Lyapunov spectra of conservative Anosov diffeomorphisms
with simple dominated splittings, and efforts have been made to extend this range \cite{CS}.
In \cite{AKU}, a flexibility result is obtained for the measure-theoretic entropies of generalized
Bowen-Series boundary maps. Flexibility of the pressure function for continuous potentials on full
shifts of sufficiently many symbols has been shown in \cite{KQ22}.
There has also been a great amount of progress toward a question posed by Katok \cite{Katok} about
whether there exist ergodic measures of every intermediate entropy between $0$ and the topological
entropy; see for example \cite{DGRZ,Sun20,Sun25} for the state of the art.

In this paper, we extend a result of Erchenko \cite{ErchenkoCircle} concerning dynamical systems on the
circle $S^1 = \R / \Z$. Before stating her result, let us first define a few terms. We say that
a continuous function $f : S^1 \to S^1$ is \emph{expanding}
if there is some $\varepsilon>0$ and $\alpha > 0$ such that for every $x,y \in S^1$ satisfying
$\abs{x-y}<\varepsilon$, we have
\[
	\abs{f(x)-f(y)}>\alpha \abs{x-y}
,\]
where $\abs{x-y}$ denotes the shortest path length joining $x$ and $y$ on $S^1 = \R/ \Z$.
For continuous piecewise $C^1$ maps, this condition means that $\inf_{x}|f'(x)|>1$, where the
infimum is taken over all points $x$ where $f'(x)$ is defined, and $f'(x)$ never switches sign.

An important class of expanding maps on $S^1$ is the class of
times-$D$ maps, which are defined as $E_D(x)=Dx\pmod 1$ for each integer $D$ such that $|D|\geq 2$.
Note that the $|D|\geq 2$ condition is necessary for such a map to be expanding.
These capture all possible topological behaviors of expanding circle maps, in the
following sense. Let us say that $f$ and $g$ are topologically conjugate if there exists a
homeomorphism $h:S^1\to S^1$ such that
\[
	h\circ f \circ h^{-1} = g
.\]
Such a homeomorphism $h$ is known as a topological conjugacy, and it is the natural notion of
equivalence within the category of topological dynamical systems.
It is a theorem of Shub \cite{Shub} that, for any expanding map $f:S^1\to S^1$,
there exists a unique integer $|D|\geq 2$ such that $f$ is topologically conjugate to $E_D$.
This integer $D$ is equal to the usual topological degree of $f$.
Thus, topological degree is a complete invariant for topological conjugacy among expanding circle maps.

A property of special interest in \cite{ErchenkoCircle}, and to us, is the Lyapunov exponent.
At a point $x\in S^1$, the \emph{Lyapunov exponent} with respect to a dynamical system $f : S^1 \to
S^1$ is
\[ 
	\lambda(x, f)=\limsup_{n\to\infty}\frac{1}{n}\log|(f^{n})'(x)|
,\]
provided that $f$ is differentiable at $x$ and at each forward iterate of $x$.
Heuristically, the Lyapunov exponent at $x$ represents the maximum average exponential rate that
points close to $x$ diverge, where the average is with respect to time.
If $\mu$ is an ergodic measure and $\log\abs{f'} \in L^1(S^1,\mu)$, 
then at $\mu$-almost every $x \in S^1$,
the limit supremum in the Lyapunov exponent is a true limit, and it takes the value
\[
	\lambda(\mu,f)=\int\log|f'|\,d\mu
.\]
The quantity $\lambda(\mu,f)$ is called the \emph{Lyapunov exponent of $\mu$ with respect to $f$}.

If $h$ is a conjugacy from $f$ to $g$ such that both $h$ and $h^{-1}$ are Lipschitz (resp.\ $C^r$),
then $h$ is called a Lipschitz (resp.\ $C^r$) conjugacy, and $f$ and $g$ are said to be Lipschitz
(resp.\ $C^r$) conjugate. These are much stronger notions of equivalence between $f$ and $g$,
since for example if $h$ is a Lipschitz conjugacy then we have
\begin{equation}\label{eq.lambdas}
	\lambda(x, f)=\lambda(h(x), g)
\end{equation} 
for each $x \in S^1$ such that both $\lambda(x,f)$ and $\lambda(h(x),g)$ are defined.
Thus, if $\mu$ is any ergodic $f$-invariant measure such that $\log|f'| \in L^1(S^1,\mu)$ and $\log|g'|
\in L^1(S^1,h_*\mu)$, then this also implies that
\[
	\lambda(\mu, f) = \lambda(h_*\mu,g)
.\]

In the other direction, the Lyapunov exponents of just the periodic points are in fact a complete
invariant for Lipschitz conjugacy among $C^2$ expanding maps. That is, if $h$ is a topological
conjugacy between two $C^2$ expanding maps $f,g : S^1 \to S^1$, and \eqref{eq.lambdas} is satisfied
for each periodic point $x$, then $h$ must be Lipschitz. See \cite[Theorem 1.2]{O'H}. In
fact, $h$ must be a $C^2$ conjugacy under these assumptions, but we avoid stating the
strongest known regularity in order to present a simplified discussion.

Now suppose that $f : S^1 \to S^1$ is an expanding piecewise $C^2$ map. 
When we say piecewise $C^r$, we always mean that $f$ is continuous, and 
$S^1$ is the union of finitely many closed intervals
$J_1,\ldots,J_k$ such that $f$ is $C^r$ on each $J_i$.
There are two interesting ergodic measures that Erchenko considers in \cite{ErchenkoCircle}.
The first is the measure of maximal entropy, which we may denote
\[
	\mu_{\mathrm{mme}} =  \mu_{\mathrm{mme}}(f) = \mu_{\mathrm{mme}}^f
,\]
depending on whether or how we wish to express the dependence on the map $f$.
This is the unique probability measure that maximizes measure theoretic entropy among all
$f$-invariant measures. The fact that it exists and is unique follows from existence of a
conjugation to $E_D$.

The second is the unique absolutely continuous invariant measure, which we denote
\[
	\mu_{\mathrm{abs}} = \mu_{\mathrm{abs}}(f) = \mu_{\mathrm{abs}}^f
.\]
Existence and uniqueness of $\mu_{\mathrm{abs}}$ follows from 
\cite[Theorem 1]{LiY}, which implies that
\[
	d\mu_{\mathrm{abs}}(x) = \rho(x)\,dx
,\]
where $\rho$ is the unique fixed point of the \emph{Perron-Frobenius operator}
\[
(\mathcal{L}_f \varphi)(x) \;=\; \sum_{y \in f^{-1}(x)} \frac{\varphi(y)}{|f'(y)|}
\]
acting on $L^1(S^1) = L^1(S^1,\mu_{\mathrm{Leb}})$, and $\mu_{\mathrm{Leb}}$ denotes Lebesgue measure.
Furthermore, the function $\rho$ is almost everywhere equal
to a function of bounded variation. See also \cite{LaY}.

In contrast with the measure of maximal entropy, $\mu_{\mathrm{abs}}$ cannot be so
easily described using a conjugacy to $E_D$. The reason for this is that 
$\mu_{\mathrm{abs}}$ may not remain an absolutely continuous measure when it is pushed to an
$E_D$-invariant measure. There is an exception to this, however.
If the conjugacy to $E_D$ is Lipschitz, or even just absolutely continuous, then $\mu_{\mathrm{abs}}$
does remain absolutely continuous after conjugation to $E_D$,
and thus it must be the Lebesgue measure after conjugation to $E_D$ by uniqueness.
Thus, if $f$ and $E_D$ are Lipschitz conjugate, then $\mu_{\mathrm{abs}} = \mu_{\mathrm{mme}}$.
Conversely, suppose that $\mu_{\mathrm{abs}} = \mu_{\mathrm{mme}}$. Since $\mu_{\mathrm{mme}}$
conjugates to Lebesgue measure, then a conjugacy with $E_D$ can be
expressed as the cumulative distribution function of $\mu_{\mathrm{mme}}$ centered at a fixed point
of $f$. But $\mu_{\mathrm{mme}}$ has a density function of bounded
variation, so the density is bounded above, and it follows from \cite[Theorem 4.2]{Liverani} that
the density function is bounded below. Therefore $f$ and $E_D$ are Lipschitz conjugate.

\begin{assumption*}
For simplicity, we assume throughout this paper that $D$ is a positive integer greater than or equal
to $2$. Corresponding statements for $D \leq -2$ can generally be shown using the same proof techniques.
This assumption implies positivity of $f'$ everywhere.
\end{assumption*} 
Let us define
\[
	\lambda_{\mathrm{abs}} = \lambda_{\mathrm{abs}}(f) \defeq \lambda(\mu_{\mathrm{abs}}^f,f), \quad
	\lambda_{\mathrm{mme}} = \lambda_{\mathrm{mme}}(f) \defeq \lambda(\mu_{\mathrm{mme}}^f,f)
.\]
As outlined in \cite{ErchenkoCircle}, we have fundamental inequalities
\begin{equation}\label{eq.ineq}
	0 < \lambda_{\mathrm{abs}} \leq \log  D \leq \lambda_{\mathrm{mme}},
\end{equation} 
and if either $\lambda_{\mathrm{abs}} = \log  D$ or $\lambda_{\mathrm{mme}} = \log D$,
then $\mu_{\mathrm{mme}} = \mu_{\mathrm{abs}}$. Thus in this case we find that $f$ must
be Lipschitz conjugate to the algebraic system $E_D$,
and so we must in fact have both 
$\lambda_{\mathrm{abs}} = \log  D$ and $\lambda_{\mathrm{mme}} = \log D$.
Outside of this restriction imposed by rigidity on the boundary of the constraints,
Erchenko shows the full flexibility of the two exponents.

\begin{thm}[Erchenko \cite{ErchenkoCircle}]\label{thm:erchenko}
	Suppose that $0 < a < \log  D < b$. Then there exists a smooth degree-$D$ 
	expanding map $f : S^1 \to S^1$ such that 
	\[
		(\lambda_{\mathrm{abs}}(f),\lambda_{\mathrm{mme}}(f)) = (a,b)
	.\]
\end{thm} 

The problems investigated in the present work are extensions of the above result
motivated by thermodynamic formalism. This involves the study of \emph{topological
pressure}, which for a continuous function $\varphi : X \to \R$ defined on a compact metric space $X$
equipped with a continuous dynamical system $f : X \to X$ is given by
\[
	P(\varphi)=\sup_\mu\left\{h(f, \mu)+\int\!\varphi \,d\mu\right\}
,\] 
where the supremum is taken over all $f$-invariant Borel probability measures, and
$h(f,\mu)$ denotes the measure-theoretic entropy. We say that an invariant measure $\mu$ is 
an \emph{equilibrium state} for $\varphi$ if it realizes the supremum defining the pressure of
$\varphi$. If $\varphi$ is a constant function, then an equilibrium measure of $\varphi$ is
precisely a measure of maximal entropy.

A simple but nontrivial example of an equilibrium state can be easily described on the $D$-sided
die-rolling space $\Sigma_D = \{0,1,\ldots, D-1\}^{\N \cup \{0\}}$,
which we equip with the left shift dynamics
\[
	\sigma : \Sigma_D \to \Sigma_D, \qquad \sigma(\omega)_i = \omega_{i+1}
.\]
Suppose that $p = (p_1,\ldots,p_D)$ is a probability vector with no zero entries, and let
\[
	\varphi_p : \Sigma_D \to \R, 
	\qquad \varphi_p(\omega) = \log p_{i+1}, \text{ where $i = \omega_0$ is the first digit of $\omega$}
.\]
Then 
$P(\varphi_p) = 0$, and the unique equilibrium state of $\varphi_p$
is the $p$-Bernoulli measure $\mu_p$, which satisfies
\[
	\mu_p(\{\omega \in \Sigma_D \colon \omega_0 = a_0, \omega_1 = a_1, \ldots, \omega_{n-1} = a_{n-1}\})
	= \prod_{i=0}^{n-1} p_{a_i+1} 
\]
for every $n \geq 1$ and every $a_0,\ldots,a_{n-1} \in \{0,\ldots, D-1\}$. See
\Cref{prop.shiftstate}.

Suppose that $f : S^1 \to S^1$ is an expanding map of degree $D$,
and suppose that $f(0) = 0$. Then the preimages of $0$, which we denote
\[0=t_0 < t_1 < t_2 < \ldots < t_{D-1} < t_D = 1, \]
give rise to a Markov partition
\[
	S^1 = [0,t_1]\cup[t_1,t_2]\cup\cdots\cup[t_{D-1},1]
.\]
We will call this Markov partition the \emph{standard Markov partition} of $f$, and 
the resulting coding map $\psi_f : \Sigma_D \to S^1$
the \emph{standard coding map} of $f$. That is, $\psi_f$ is characterized by
\[
	f^{n}(\psi_f(\omega)) \in [t_{\omega_n}, t_{\omega_n+1}]
\]
for each $n \geq 0$. Given $x \in S^1$, we say that a \emph{(standard) coding} of $x$ with respect
to $f$ is any $\omega \in \Sigma_D$ such that $\psi_f(\omega) = x$.
Given expanding maps $f , g : S^1 \to S^1$ of degree $D$ such that $f(0) = g(0) = 0$, then we say
that a conjugacy $h$ between $f$ and $g$ is \emph{standard} if $h(0) = 0$ and $h$ is
orientation-preserving. Between any two degree-$D$ expanding maps, there is a unique standard
conjugacy $h$, and this standard conjugacy preserves the standard codings.

Another way to interpret the codings of points in $S^1$ uses base-$D$ expansions.
It is not hard to show that 
\[
	\psi_{E_D}(\omega) = \sum_{n=0}^{\infty} \frac{\omega_n}{D^{n+1}} = 0.\omega_0\omega_1\ldots_D
,\]
where the subscript $D$ denotes a base-$D$ expansion. Thus we can write
\[
	\psi_f(\omega) = h(0.\omega_0\omega_1\omega_2\ldots_D)
,\]
where $h$ is the standard conjugacy from $E_D$ to $f$. That is, a coding of $x \in S^1$
with respect to $f$ is precisely a base-$D$ representation of $x$ after applying the standard
conjugacy to $E_D$. From this, we see that a point $x \in S^1$ has at most two codings with respect
to $f$, and it has two codings precisely when it has a coding ending with either all $0$'s or all
$(D-1)$'s.

Using $\psi_f$, we transfer the definitions of $\varphi_p$ and $\mu_p$ to $S^1$. Given any expanding
map $f : S^1 \to S^1$ of degree $D$, we set
\[
	\mu_p^f = \mu_p(f) \defeq (\psi_f)_*\mu_p
.\]
We might also drop $f$ from the notation, viewing $\mu_p$ as an $f$-invariant measure on $S^1$
instead of a measure on $\Sigma_D$ whenever the map $f$ is clear from context.
Using $\mu_p$ we define a new Lyapunov exponent of $f$,
\[
	\lambda_p = \lambda_p(f) \defeq \lambda(\mu^f_p,f)
.\]
Additionally, we define a function on $S^1$ by
\[
	\varphi_p^f(x) =  \varphi_p(f)(x) \defeq
	\begin{cases} 
		\log(p_1),&  x \in [t_0, t_1), \\
		\log(p_2),&  x \in [t_1, t_2), \\
		\quad\vdots &  \qquad\vdots \\
		\log(p_D),& x \in [t_{D-1}, t_D),
	\end{cases}
\]
where again $0=t_0 < t_1 < \cdots < t_{D-1} < t_D = 1$ are preimages of the fixed point $0$.
Note that for any $x \in S^1$ and any standard coding $\omega$ of $x$ with respect to $f$,
then $\varphi_p^f(x) = \varphi_p(\omega)$, except possibly if $x$ is equal to one of the $t_n$.
Despite that discrepancy, we will still sometimes think of $\varphi_p$ as a function on $S^1$
instead of $\Sigma_D$, sometimes dropping $f$ from the notation.

Finally, let us consider the map $E_p : S^1 \to S^1$ defined by
\[
	E_p(x) = \frac{1}{p_i}\left(x-\tsum_{j=1}^{i-1}p_{j}\right)
	\text{ if } \,\, x \in \left[\tsum_{j=1}^{i-1}p_{j}, \tsum_{j=1}^{i}p_{j}\right),
	\text{ where }\,\, 1 \leq i \leq D
.\]
That is, $E_p$ is a continuous piecewise linear map such that $E_p(0) = 0$,
with sequence of slopes $p_1^{-1},\ldots,p_{D}^{-1}$ corresponding to each time $E_p$
wraps the circle around itself. It is straightforward to check that $E_p$ preserves Lebesgue
measure, and in fact we have $\mu_p^{E_p} = \mu_{\mathrm{Leb}}$.
Thus in general we may write $\mu^f_p = h_*\mu_{\mathrm{Leb}}$, where $h$ is the standard conjugacy from
$E_p$ to $f$. So $E_p$ plays the same role for $\mu_p$ that $E_D$ played for
$\mu_{\mathrm{mme}}$.

We have fundamental inequalities
\begin{equation}\label{eq.p-ineq}
	\log \min_i p_i < \lambda_{\mathrm{abs}} + \tint \varphi_{p}\,d\mu_{\mathrm{abs}} 
	\leq \, 0 \, \leq \lambda_p + \tint \varphi_p\,d\mu_p.
\end{equation} 
Furthermore, either of the above equalities with $0$ occurs if and only if the standard
conjugacy of $f$ with $E_p$ is Lipschitz, in which case both equalities with $0$ occur. See
\Cref{thm.main} for a proof. We show that these are the only restrictions, even among smooth maps.

\begin{thmx}\label{thmx:p}
		Let $a,b$ be any real numbers such that 
		\[
			 \log\min_{i} p_i< a < 0 < b.
		\]
		Then there exists a smooth degree-$D$ expanding map $f : S^1 \to S^1$ such that $f(0) = 0$
		and
		\[
			\left((\lambda_{\mathrm{abs}}+\tint\varphi_p\,d\mu_{\mathrm{abs}})(f)
			,\,\,(\lambda_{p}+\tint\varphi_p\,d\mu_{p})(f)\right)
			=(a,b)
		.\]
\end{thmx}

\begin{remark}
	In the case where all the $p_i$ are equal, then we have $E_p = E_D$, and therefore
	$\mu_p = \mu_{\mathrm{mme}}$ since both measures correspond to Lebesgue measure after a
	conjugation to $E_D$. The inequalities \eqref{eq.p-ineq}
	become
	\[
		-\log D < \lambda_{\mathrm{abs}} - \log D \leq 0 \leq \lambda_{\mathrm{mme}}-\log D
	,\]
	which are equivalent to \eqref{eq.ineq}, and we recover 
	\Cref{thm:erchenko} as a special case of \Cref{thmx:p}.
\end{remark} 

For our next result, assuming that $f$ is a smooth expanding circle map,
then we define the exponents $\overline{\lambda} = \overline{\lambda}(f)$ and
$\underline{\lambda} = \underline{\lambda}(f)$ by
\[
	\overline{\lambda}(f) = \sup_{\mu}\lambda(\mu,f), \quad \underline{\lambda}(f) = \inf_\mu
	\lambda(\mu,f)
,\]
where the supremum and infimum are taken over Borel $f$-invariant probability measures $\mu$.
Since in this case we are assuming that $\log f'$ is continuous, then the supremum and infimum are
actually a maximum and a minimum, respectively, because the collection of 
$f$-invariant Borel probability measures is weak* compact.

These exponents naturally arise in the following way. Given a continuous
potential function $\varphi : X \to \R$ and a continuous dynamical system 
$f : X \to X$ defined on a compact metric space $X$, there is a well-studied function, called the
\emph{pressure function}, which is a convex function $F : \R \to \R$ defined by
\[
	F_\varphi(t) = P(t\varphi)
.\]
If $X = S^1$ and $f$ is a smooth expanding map,
then for the so-called \emph{geometric potential} $\varphi = -\log\abs{f'}$,
its pressure function $F_{\varphi}$ satisfies
\[
	F_{\varphi}'(0) = -\lambda_{\mathrm{mme}}(f), \quad F_{\varphi}'(1) = -\lambda_{\mathrm{abs}}(f)
.\]
Thus the problem of prescribing values for $\lambda_{\mathrm{mme}}$ and $\lambda_{\mathrm{abs}}$
turns into a problem of prescribing properties of the pressure function of the geometric potential.
See for example some of the discussion in \cite{ErchenkoTorus}.
This makes the study of $\overline{\lambda}(f)$ and $\underline{\lambda}(f)$ much more natural,
since these appear in the slopes of the asymptotes of the pressure function of the geometric
potential $\varphi$:
\[
	\lim_{t \to \infty} F_{\varphi}'(t) = -\underline{\lambda}(f),
	\quad \lim_{t\to -\infty} F_{\varphi}'(t) = -\overline{\lambda}(f)
.\]
It appears as a question in \cite{ErchenkoTorus} whether or not any ``reasonable" function $F : \R
\to \R$ can be obtained as the pressure function $F_{\varphi}$ of the geometric potential.
The question there is in the context of smooth area-preserving Anosov diffeomorphisms of the torus,
but the question applies equally well for smooth expanding maps of the circle. It is proved
independently in \cite{KQ26, MP} that not every such $F$ appears as such a pressure
function given enough regularity of the potential,
and their results apply to our case on the circle as well. However, these results do not
rule out flexibility of the quadruplet
$(\underline{\lambda},\lambda_{\mathrm{abs}},\lambda_{\mathrm{mme}},\overline{\lambda})$, which we
would expect to take on any value $(A,a,b,B)$ for any  $0 < A < a < \log 2 < b < B$. We obtain
a partial result in this direction.

\begin{thmx}\label{thmx.AabBflex}
For any real numbers $a$ and $b$ that satisfy
\[
	0 < a < \log D < b
,\]
there exist $0 < \hat{A} \leq a$ and $\hat{B} \geq b$ such that for any
$0 < A < \hat{A}$ and $B > \hat{B}$,
there exists a smooth degree-$D$ expanding map $f : S^1 \to S^1$ such that
\[(\underline{\lambda}(f), \lambda_{\mathrm{abs}}(f), \lambda_{\mathrm{mme}}(f),
\overline{\lambda}(f)) = (A,a,b,B).\]
\end{thmx}

\begin{corx}
For any positive integer $D > 1$ and real numbers $a$ and $b$ that satisfy \[0 < a < \log D < b,\]
there exist uncountably many smooth degree-$D$ expanding maps
$f : S^1 \to S^1$, no two of which are Lipschitz conjugate, satisfying
\[
	(\lambda_{\mathrm{abs}}(f),\lambda_{\mathrm{mme}}(f)) = (a,b)
.\]
\end{corx}

A rough outline of the paper is as follows.
In \Cref{sec.main}, we investigate the natural domain of the invariants shown to be flexible in
\Cref{thmx:p}. In \Cref{s.continuity}, we prove the continuity of the Lyapunov exponents
$\lambda_\mathrm{abs}$ and $\lambda_p$, and the invariant densities $\rho$, as the
expanding circle map changes, under relatively mild conditions.
We also use \Cref{s.continuity} to define our
smoothing operation and show that this operation preserves these mild conditions. Finally, in
\Cref{sec:AabBflex} we prove \Cref{thmx.AabBflex}, and then in \Cref{sec:p} we prove
\Cref{thmx:p}.

\subsection*{Acknowledgements} This work originated from the 2025 RTG Dynamics REU at Northwestern
University, under the mentorship of Dr.\ Redmond McNamara and the last named author. 
We would like to thank Dr.\ McNamara
for all of his work teaching the group the requisite dynamics to understand the project,
and offering his guidance throughout the research process. We would also like to
thank Professors Keith Burns and Aaron Brown for generously offering their expertise in the field.
Finally, we extend our gratitude to Professors\ Aaron Peterson and Bryna Kra, and all others
that made the REU possible. The REU was funded by NSF grant DMS-2136217, and the last named author
was partially supported by the same grant.

\subsection*{Statement on AI use}
No generative AI was used in the writing of this paper. The authors take full responsibility for the
correctness of the statements and arguments herein.

\section{A motivating result for \texorpdfstring{\Cref{thmx:p}}{Theorem A}}\label{sec.main}

In this section we show how the following statement establishing the natural domain of the
$p$-weighted invariants in \Cref{thmx:p} can be derived from existing results in the 
literature.
\begin{thm}\label{thm.main}
	Suppose that $f : S^1 \to S^1$ is an expanding piecewise $C^2$ map with $f(0) = 0$. Then we have
	\[
		\left(\lambda_{\mathrm{abs}} + \tint \varphi_p
		\,d\mu_{\mathrm{abs}}\right)(f) \leq 0 \leq \left(\lambda_p + \tint \varphi_p \,d\mu_p\right)(f)
	.\]
	Either equality happens if and only if the standard conjugacy between $f$ and $E_p$ is
	a Lipschitz conjugacy, in which case both equalities are true.
\end{thm}

Throughout this section we assume that $f$ satisfies the conditions of the theorem, unless we state
otherwise.

\begin{lem}\label{lem.gp}
	We have
	\[
	\left(\lambda_p+\tint\varphi_p\,d\mu_p\right)(E_p)
	=\left(\lambda_\mathrm{abs}+\tint\varphi_p\,d\mu_\mathrm{abs}\right)(E_p) 
	= 0
	.\]
\end{lem}
\begin{proof}
	The first equality is obvious because $\mu_p = \mu_\mathrm{abs} = \mu_{\mathrm{Leb}}$
	for the map $E_p$. To show the last equality, we write
	\[
		\left(\lambda_\mathrm{abs}+\tint\varphi_p\,d\mu_\mathrm{abs}\right)(E_p) 
		= \tint(\log E_p'(x) + \varphi_p(x))\,dx
	,\]
	and then observe from definitions that $\log E_p' = -\varphi_p$ almost everywhere.
\end{proof}

\begin{cor}\label{cor.easyway}
If the standard conjugacy between $f$ and $E_p$ is a Lipschitz conjugacy, then both
equalities hold in \Cref{thm.main}.
\end{cor} 
\begin{proof}
	Let $h$ be the standard conjugacy from $f$ to $E_p$. Since $h$ is Lipschitz, then
	$h_*\mu^f_{\mathrm{abs}}$ is absolutely continuous, and hence it must be $\mu_{\mathrm{Leb}}$ since
	$E_p$ has a unique absolutely continuous invariant measure by \cite{LiY}. Thus $\mu^f_{\mathrm{abs}} =
	\mu^f_p$ since both of these measures correspond to $\mu_{\mathrm{Leb}}$ under $h$.
	So it suffices to check only one of the equalities of \Cref{thm.main} holds.

	Since $h$ and $h^{-1}$ are both Lipschitz, then there are constants $0 < k \leq K$
	independent of $x,n$ such that
	\[
		k(f^n)'(x) \leq (E_p^n)'(h(x))) \leq K(f^n)'(x)
	\]
	wherever these derivatives make sense.
	Since $f'$ and $E_p'$ are undefined at only finitely many points, and
	$\mu^f_{p}$ has no atoms, the derivatives make sense $\mu^f_p$-almost everywhere.
	Taking logarithms, dividing by $n$, and integrating with
	respect to $\mu^f_{p}$, we obtain
	\[
		\frac{1}{n}\int \log\, (f^n)'\,d\mu^f_{p} + \frac{1}{n} \log k
		\leq \frac{1}{n}\int \log\, (E_p^n)' \,d(h_*\mu^f_{p})
		\leq \frac{1}{n}\int \log\, (f^n)'\,d\mu^f_{p} +\frac{1}{n} \log K
	.\]
	Then we can use the chain rule almost everywhere, measure invariance, and the equality $h_*\mu^f_p
	= \mu_p^{E_p}$ to obtain
	\[
		\lambda_{p}(f) +  \frac{1}{n} \log k
		\leq \lambda_{p}(E_p)
		\leq \lambda_{p}(f) + \frac{1}{n}\log K
	.\]
	Taking the limit as $n \to \infty$, we find that $\lambda_{p}(f) 
	= \lambda_{p}(E_p)$. On the other hand, by definition of $\varphi_p$ and $\mu_p$, we can calculate
	\[
		\tint\varphi_p\,d\mu_p = p_1\log p_1 + \ldots + p_D\log p_D
	,\]
	independent of the expanding map. Therefore we have
	\[
		\left(\lambda_p+\tint\varphi_p\,d\mu_p\right)(f) =
		\left(\lambda_p+\tint\varphi_p\,d\mu_p\right)(E_p) = 0
	.\qedhere\]

\end{proof}

 Let us now move our attention toward the first inequality of \Cref{thm.main}.
\begin{prop}\label{prop.shiftstate}
	On the shift space $\Sigma_D$, the measure $\mu_p$ is the unique equilibrium state for
	$\varphi_p$, and we have $P(\varphi_p) = 0$.
\end{prop}

\begin{proof}
	Since $\varphi_p$ is H\"older continuous on $\Sigma_D$, then by
	\cite[Theorem 1.22]{Bowen}, the function $\varphi_p$ has a unique equilibrium state.
	To show that $\mu_p$ is that equilibrium state, and the pressure is 0,
	we only have to check that $\mu_p$ satisfies the \emph{Gibbs property for $\varphi_p$ of
	exponent 0}, as defined in \cite[Theorem 1.4]{Bowen}. This follows
	immediately from the fact that, for any $\omega \in \Sigma_D$, we have
	\[
		\mu_p(\{\omega' \in \Sigma_D \colon \omega'_0 = \omega_0, \ldots, \omega'_{n-1} = \omega_{n-1}\})
		= \prod_{i=0}^{n-1}p_{\omega_i+1}
		= \mathrm{\exp}\left(\sum_{i=0}^{n-1}\varphi_p(\sigma^i(\omega))\right)
	.\qedhere\]
\end{proof} 

\begin{prop}\label{prop.lower}
We have
\[
\left(\lambda_\mathrm{abs} + \tint \varphi_p\,d\mu_\mathrm{abs}\right)(f) \leq 0
,\]
with equality only if $\mu_p^f = \mu_\mathrm{abs}^f$.
\end{prop}
\begin{proof}
	By \cite[Theorem D]{BL}, we have $h(\mu_\mathrm{abs},f) = \lambda_\mathrm{abs}(f)$.
	Also, since $\mu_\mathrm{abs}$ has no atoms, then the
	coding map of $f$ is invertible $\mu_\mathrm{abs}$-almost everywhere. Thus there is a unique
	invariant measure on $\Sigma_D$, which we still denote $\mu_\mathrm{abs}$, that corresponds to
	$\mu_\mathrm{abs}$ under the coding $\psi_f$. Using \Cref{prop.shiftstate} and the definition of
	topological pressure, we have
	\[
		\left(\lambda_\mathrm{abs} + \tint \varphi_p\,d\mu_\mathrm{abs}\right)(f)
		= h(\mu_\mathrm{abs},f) + \tint \varphi_p\,d\mu_\mathrm{abs} 
		= h(\mu_\mathrm{abs},\sigma) + \tint\varphi_p\,d\mu_\mathrm{abs}
		\leq 0
	.\]
	If equality occurs, then $\mu_\mathrm{abs}$ and $\mu_p$ are equal on the coding by uniqueness
	of $\mu_p$ as an equilibrium state of $\varphi_p$ on $\Sigma_D$,
	and hence $\mu_\mathrm{abs}$ and $\mu_p$ are equal as measures on $S^1$.
\end{proof}

To understand the other inequality of \Cref{thm.main}, 
we first have to verify the following technical condition 
that says that $\mu_p$ does not assign too much measure close to the points
where $f$ is not $C^2$. The condition comes from \cite{Ledrappier}, and it
is stated in terms of the \emph{natural extension} $(Y, \bar f, \bar\mu_p)
\overset{\Pi}{\rightarrow} (S^1, f, \mu_p)$.
\begin{lem}\label{lem.nondegenerate}
	Let $B = \{b_1,\ldots,b_k\}$ be the collection of endpoints of the finitely many closed
	intervals on which $f$ is $C^2$, and for $y \in Y$ let $\delta(y) = \min_i|\Pi(y)-b_i|$.
	Then, for $\bar\mu_p$-almost every $y \in Y$, we have
	\[
		\lim_{n\to\infty} \frac{1}{n}\log \delta(\bar f^{-n} y) = 0
	.\]
\end{lem}

Before proving \Cref{lem.nondegenerate}, we need a few more lemmas. 
The next lemma is standard, but it is difficult to find a good reference for this particular setting.
\begin{lem}\label{lem.holderconj}
	If $f_1$ and $f_2$ are two Lipschitz expanding maps of the circle,
	then any topological conjugacy between $f_1$ and $f_2$ is H\"older continuous.
\end{lem}
\begin{proof}
	Let $h$ be a topological conjugacy from $f_1$ to $f_2$.
	Choose $\beta \geq \beta'>1$ and $\delta>0$ so that 
	\begin{equation}\label{eq.expandcontract}
		\abs{x-y} \leq \delta \implies \beta'\abs{x-y} \leq \abs{f_i(x)-f_i(y)} \leq \beta\abs{x-y}
	\end{equation}
	for each $x,y \in S^1$ and each $i=1,2$. Also choose $\varepsilon \in (0,\delta]$ so that
	\[
	\abs{x-y} \leq \varepsilon \implies \abs{h(x)-h(y)} \leq \delta
	.\]
	Suppose that $\abs{x-y} \leq \varepsilon$, and note that by \eqref{eq.expandcontract} we also have
	\[
		\abs{f_1^n(x)-f_1^n(y)} \leq \varepsilon,
	\]
	for every integer $n$ satisfying $0 \leq n \leq -\frac{\log\abs{x-y} - \log \varepsilon}{\log\beta}$.
	For every such $n$, we therefore have
	\[
		\abs{h(f^n_1(x))-h(f^n_1(y))} \leq \delta, \quad 
		\text{i.e.}\,\, \abs{f^n_2(h(x))-f^n_2(h(y))} \leq \delta.
	\]
	Applying \eqref{eq.expandcontract} repeatedly, we learn that
	\[
		\abs{h(y) - h(x)} \leq (\beta')^{-n}\delta
	\]
	for every such $n$. 
	Plugging in $n = \left\lfloor -\frac{\log\abs{x-y} - \log \varepsilon}{\log\beta} \right\rfloor$
	gives the desired H\"older continuity.
\end{proof}

\begin{lem}\label{lem.integrable}
	For any $x_0 \in S^1$, we have $\int \log\abs{x-x_0}\,d\mu_p(x) > -\infty$.
\end{lem}
\begin{proof}
	Let $h$ be the standard conjugacy from $E_p$ to $f$, so that  $h_*(\mu_{\mathrm{Leb}}) = \mu_p$.
	Using the fact that $h^{-1}$ is H\"older continuous by \Cref{lem.holderconj} and therefore $\abs{h(x)-h(x_0)}
	\geq C^{-1}\abs{x-x_0}^{\frac{1}{\alpha}}$ for some $C > 0$ and $\alpha \in (0,1]$, we have
	\begin{align*}
		&\phantom{\geq}\,\,\,\int \log\abs{x-x_0}\,d\mu_p(x) = \int \log\abs{h(x)-h(x_0)}\,dx \\
		&\geq \int \log C^{-1}\abs{x-x_0}^{\frac{1}{\alpha}}\,dx
		= -\log C + \frac{1}{\alpha}\int \log\abs{x-x_0}\,dx,
	\end{align*} 
	and the result follows from calculus.
\end{proof}

\begin{proof}[Proof of \Cref{lem.nondegenerate}]
	It is equivalent to check that, for each $1 \leq i \leq k$, we have
	\begin{equation}\label{eq.nondegenerate}
		\lim_{n\to\infty} \frac{1}{n}\log\abs{\Pi(\bar f^{-n}y)-b_i} = 0
	\end{equation}
	for $\bar \mu_p$-almost every $y\in Y$. Note that, by \Cref{lem.integrable}, and since $\mu_p =
	\Pi_*\bar\mu_p$, we have
	\[
	\int \log\abs{\Pi(y) - b_i}\,d\bar\mu_p(y) = \int \log\abs{x-b_i}\,d\mu_p(x) > -\infty
	.\]
	Since $\mu_p$ is ergodic, then $\bar\mu_p$ is ergodic with respect to $\bar f$ and therefore
	$\bar f^{-1}$. Hence \eqref{eq.nondegenerate} follows
	from the Birkhoff ergodic theorem for $\bar f^{-1}$ and the fact that 
	$\log\abs{\Pi(y)-b_i}$ is in $L^1(\bar\mu_p)$.
\end{proof}

With this technical result aside, we can now treat
the remaining inequality in \Cref{thm.main}.

\begin{prop}\label{prop.upper}
	We have
	\[
		0 \leq \left(\lambda_p + \tint \varphi_p\,d\mu_p\right)(f)
	,\]
	with equality only if $\mu^f_p = \mu^f_\mathrm{abs}$.
\end{prop}
\begin{proof}
	We know that $0 = h(\mu_p,f) + \int \varphi_p\,d\mu_p$, and so the inequality follows from the
	fact that  $h(\mu_p,f) \leq \lambda_p(f)$ from \cite[Theorem 7.1]{BL}. If equality occurs, then
	$h(\mu_p,f) = \lambda_p(f)$. Then, since $\mu_p$ has positive entropy and 
	is non-degenerate in the sense of \cite{Ledrappier}
	by \Cref{lem.nondegenerate}, it follows from \cite[Theorem 3]{Ledrappier} that $\mu_p =
	\mu_\mathrm{abs}$.
\end{proof}

Thus far we have shown that,
if the standard conjugacy between $f$ and $E_p$ is a Lipschitz conjugacy,
then both inequalities in the theorem are equalities by \Cref{cor.easyway}.
From \Cref{prop.lower,prop.upper}, we have that the inequalities hold in
general, and either equality implies that $\mu_p = \mu_\mathrm{abs}$.
Let $h$ be the standard topological conjugacy from $f$ to $E_p$.
If $\mu_p = \mu_\mathrm{abs}$, then since $h_*\mu_\mathrm{abs} = h_*\mu_p = \mu_{\mathrm{Leb}}$,
$h(0) = 0$, and $h$ is orientation preserving, we may write
\[
	h(x) = \int_{0}^{h(x)}\!dx = \int_{h(0)}^{h(x)}\!dx = \int_0^x d\mu_\mathrm{abs}
	= \int_{0}^{x}\rho(x)\,dx
.\]
The conclusion that $h$ is a Lipschitz conjugacy
follows if we can establish that $\rho$ and $1 / \rho$ are both in $L^\infty(\mu_{\mathrm{Leb}})$.
Since $\rho$ is almost everywhere equal to a function of bounded variation by \cite{LaY}, then
$\rho \in L^\infty$ a fortiori. On the other hand, the fact that $1 / \rho \in L^\infty$
follows from \cite[Theorem 4.2]{Liverani}. This completes the proof of \Cref{thm.main}.

\section{Continuity results}\label{s.continuity}
\subsection{Main continuity theorem}
\begin{definition}
	Given a function $\varphi : S^1 \to \R$ and an interval $I \subseteq S^1$, we define
	\[
		\Vi{I}\varphi 
		= \sup_{\{x_0 < \cdots < x_n\} \subseteq I}\tsum_{k=1}^{n}\abs{\varphi(x_{k})-\varphi(x_{k-1})}
	,\]
	called the \emph{variation} of $\varphi$ over the interval $I$. If $\varphi$ is only well-defined
	on a subset of $I$, then we still define $\Vi{I}\varphi$ by adding the stipulation that each $x_k$
	from the supremum is chosen to lie in the domain of $\varphi$. For $I = S^1$ there is the small
	point that one should include the term $\abs{\varphi(x_0)-\varphi(x_n)}$ in the sum as well, and
	we set $\V\varphi = \Vi{S^1}\varphi$.
\end{definition} 

\begin{thm}\label{main:continuity}
	Let $(f_t)_{t\in T}$ be a family of degree-$D$ 
	expanding piecewise $C^2$ maps of the circle, parametrized over some metric space $T$, such that
	\begin{enumerate}[label=(\alph*)] 
		\item\label{item:a} $t \mapsto f_t$ is continuous with respect to the uniform norm in $C^0$,
		\item\label{item:b} there exists $m > 1$ such that $f'_t(x)\geq m$
			for all $t\in T$ wherever defined, and
		\item\label{item:c} there exists $V \geq 0$ such that 
			$\V f'_t \leq V$ for all $t \in T$.
	\end{enumerate}
	Let $\rho_t$ denote the unique invariant density of $f_t$ with respect to $\mu_{\mathrm{Leb}}$.
	Then $t\mapsto \rho_t$ is continuous in the $L^1$ norm, and $t\mapsto \lambda_{\mathrm{abs}}(f_t)$
	and $t \mapsto \lambda_{\mathrm{mme}}(f_t)$ are continuous. Furthermore, if $f_t(0) = 0$ for each
	$t \in T$, thus ensuring $\lambda_p(f_t)$ is well-defined, then $t\mapsto \lambda_{p}(f_t)$ is
	continuous.
\end{thm}

\begin{lem}\label{lem:uniformtoL1}
	Suppose that $(f_t)_{t\in T}$ is a family of piecewise $C^1$ circle maps,
	and suppose that there is some $V \geq 0$ such that $\V f'_t \leq V$ for every $t \in T$.
	Then continuity of $t \mapsto f_t$ in the uniform norm implies continuity of
	$t \mapsto f'_t$ in $L^1$.
\end{lem} 
\begin{proof}

	Break $S^1$ into $n$ intervals $I_1,\ldots,I_n$ of equal width, and let the
	endpoints be denoted $0 = x_0 < x_1 < \ldots < x_n = 1$. On any $I_k$ we have
	\begin{align*}
		\tint_{\!\! I_k} \abs{f'_t(x)-f'_s(x)}\,dx 
		&\leq \tint_{\!\! I_k}(|n\tint_{\!\! I_k}f'_t(y)\,dy-n\tint_{\!\! I_k}f'_s(y)\,dy|+\Vi{I_k}(f'_t)
		+ \Vi{I_k}(f'_s))\,dx \\
		&= |\tint_{\!\! I_k}f'_t(y)\,dy - \tint_{\!\! I_k}f'_s(y)\,dy|
		+ \tfrac{1}{n}\Vi{I_k}(f'_t)+\tfrac{1}{n}\Vi{I_k}(f'_s) \\
		&=  \abs{f_t(x_k)-f_t(x_{k-1})-f_s(x_k)+f_s(x_{k-1})}
		+ \tfrac{1}{n}\Vi{I_k}(f'_t)+\tfrac{1}{n}\Vi{I_k}(f'_s) \\
		&\leq 2 \abs{f_t-f_s}_\infty
		+ \tfrac{1}{n}\Vi{I_k}(f'_t)+\tfrac{1}{n}\Vi{I_k}(f'_s),
	\end{align*} 
	and hence summing over $k$ we obtain
	\[
		\norm{f'_t - f'_s}_1 \leq 2n\abs{f_t-f_s}_\infty + \tfrac{2}{n}V
	.\]
	Suppose that $\varepsilon > 0$. Choose $n$ so that $\frac{2}{n}V < \frac{\varepsilon}{2}$, and
	then choose $\delta > 0$ so that $\delta < \frac{\varepsilon}{4 n}$. If $\abs{f_t-f_s}_\infty <
	\delta$, it follows from the preceding argument that $\norm{f'_t-f'_s}_1 < \varepsilon$.
\end{proof} 

\begin{lem}\label{lem:recenter}
	Suppose that $(f_t)_{t\in T}$ is a family satisfying the conditions of \Cref{main:continuity},
	and suppose that for some $t_0 \in T$ we have $f_{t_0}(0) = 0$.
	Then there exists a neighborhood $U \ni t_0$ of $t_0$ in $T$ such that the recentered maps
	\[
		\hat{f}_t : S^1 \to S^1, \qquad \hat{f}_t(x) = f_t(x + a_t) - a_t
	,\]
	where $a_t$ is the closest fixed point of $f_t$ to $0$, also satisfy the conditions of
	\Cref{main:continuity} for $t \in U$. Furthermore, we have
	\[
		\lambda_{\mathrm{abs}}(\hat{f}_t) = \lambda_{\mathrm{abs}}(f_t) \text{ and }
		\lambda_{\mathrm{mme}}(\hat{f}_t) = \lambda_{\mathrm{mme}}(f_t)
	.\]
\end{lem} 
\begin{proof}
	Since $f_t$ depends continuously on $t$ in the uniform norm, we can choose some neighborhood
	$U \ni t_0$ of $t_0$ such that the fixed points $a_t$ close to $0$ depend continuously on $t$;
	see for example the proof of \cite[Theorem 2.4.6]{KH}. Since $\hat{f}_t'(x) = f_t'(x + a_t)$, then
	clearly \ref{item:b} and \ref{item:c} are still satisfied for the family $(\hat{f}_t)_{t\in U}$.
	To see that \ref{item:a} is satisfied, note that since $\int_{S^1}f_t'(x)\,dx = D$, then
	$f_t'(x) \leq D + V$ wherever defined, and hence we have
	\begin{align*}
		|\hat{f}_t(x) - \hat{f}_s(x)| 
		&\leq \abs{a_t-a_s} + |f_t(x+a_t)-f_s(x+a_s)| \\
		&\leq \abs{a_t-a_s} + |f_t(x+a_s)-f_s(x+a_s)| + (D+V)\abs{a_t-a_s}\\
		&\leq (D+V+1)\abs{a_t-a_s}+\abs{f_t-f_s}_\infty,
	\end{align*} 
	which tends to $0$ uniformly in $x$ as $t \to s$ by continuity of $a_t$ and continuity
	of $f_t$ in the uniform norm. Finally, it is easy to show that
	$\lambda_{\mathrm{abs}}(\hat{f}_t) = \lambda_{\mathrm{abs}}(f_t)$ and
	$\lambda_{\mathrm{mme}}(\hat{f}_t) = \lambda_{\mathrm{mme}}(f_t)$
	by applying an argument similar to \Cref{cor.easyway}, since $f_t$ and $\hat{f}_t$ are
	Lipschitz conjugate.
\end{proof} 

We are now ready to begin the proof of \Cref{main:continuity},
which follows Lemmas 4.1 and 4.2 from \cite{ErchenkoCircle}. 
By assumption, since each $f_t'$ has average value $D$ and total variation $V$, then we have $f_t'
\leq D + V$. We let $M = D + V$ be this upper bound on $f'_t$ for the rest of the proof.

\textbf{Continuity of the invariant densities $\rho_t$ and the exponent
$\lambda_{\mathrm{abs}}(f_t)$}.
First, we prove a lemma identical to \cite[Lemma 4.3]{ErchenkoCircle} adapted to our setting.
See also \cite[Lemma 4]{GoraBoyarsky}.
\begin{lem}\label{lem:strongconvergence}
	Suppose that $(f_t)_{t\in T}$ satisfies the conditions of \Cref{main:continuity}, and let
	$\mathcal{L}_t = \mathcal{L}_{f_t}$ denote the Perron-Frobenius operator of $f_t$. Then $t \mapsto
	\mathcal{L}_t$ is continuous in the strong operator topology. That is,
	for any $F \in L^1(S^1)$ and any $s \in T$, we have
	\[
		\lim_{t \to s} \tint_{\!S^1}\abs{\mathcal{L}_t F(x) - \mathcal{L}_{s} F(x)}\,dx = 0
	.\]
\end{lem} 
\begin{proof}
	It is enough to prove this assuming that $F$ is continuous since continuous functions are dense in
	$L^1$. Choose a fixed point $a_{s}$ of $f_{s}$, and let $\varepsilon > 0$. 
	Choose a neighborhood $U \ni s$ of $s$ in $T$ and a neighborhood $B \ni a_{s}$ of
	$a_{s}$ in $S^1$ with $\mu_{\mathrm{Leb}}(B) < \varepsilon$ such that the fixed points 
	$a_t$ of $f_t$ closest to $a_{s}$ stay in $B$ for all $t \in U$.
	This is possible to do using methods similar to the proof
	of \cite[Theorem 2.4.6]{KH}, for example. Let $a_t =
	a^0_t < a^1_t < \ldots < a^{D-1}_t$ be the elements of $f_t^{-1}(a_t)$, ordered counterclockwise.
	Let $I^k_{t}$ denote the interval $[a^k_t,a^{k+1}_t)$ for each $0 \leq k \leq D-1$, where we
	define $a^D_t = a_t$. Let $\phi_t^k = (\left. f_t \right|_{I^k_t})^{-1}$. Then for each $k$, 
	the restriction of $\phi^k_t$ to $B^\mathrm{c}$ depends continuously on $t$ in the 
	uniform norm for $t \in U$. We write
	\begin{align*}
		&\phantom{\leq}\,\, \int_{B^\mathrm{c}}\abs{\mathcal{L}_tF(x)-\mathcal{L}_{s}F(x)}\,dx \\
		&\leq \sum_{k=1}^{D}\int_{\!B^c}\abs{F(\phi^k_t(x))}\abs{(\phi^k_t)'(x) -(\phi^k_{s})'(x)}\,dx
		+\sum_{k=1}^{D}\int_{\!B^c}\abs{F(\phi^k_t(x))-F(\phi^k_{s}(x))}(\phi^k_{s})'(x)\,dx\\
		&\leq \sum_{k=1}^{D}\abs{F}_\infty
		\int_{B^\mathrm{c}}|(\phi^k_t)'(x)-(\phi^k_{s})'(x)|\,dx +
		\sum_{k=1}^{D}\omega_F\left(\sup_{x\in B^\mathrm{c}}\abs{\phi^k_t(x)-\phi^k_{s}(x)}\right)
		m^{-1},
	\end{align*} 
	where $\omega_F$ is the modulus of continuity of $F$.
	The second term approaches zero as $t \to s$ since $\phi^k_t$ approaches $\phi^k_{s}$ uniformly on
	$B^\mathrm{c}$.  Choose a continuous function $g \in C(S^1)$
	so that $\abs{g-1/f'_{s}}_\infty < \varepsilon$. Then for each $k$ we have
	\begin{align*}
		&\phantom{\leq}\,\,
		\int_{B^\mathrm{c}} \abs{(\phi^k_t)'(x)-(\phi^k_{s})'(x)}\,dx = \int_{B^\mathrm{c}}\abs{1
		/f'_t(\phi^k_t(x)) - 1 /f'_{s}(\phi^k_{s}(x))}\,dx \\
		&\leq \int_{B^\mathrm{c}}\abs{1 / f'_t(\phi^k_t(x))- 1 / f'_{s}(\phi^k_t(x))}\,dx
		+ \int_{B^\mathrm{c}}\abs{ 1 / f'_{s}(\phi^k_{t}(x)) - 1 / f'_{s}(\phi^k_{s}(x))}\,dx\\
		&\leq \norm{1/f'_t-1/f'_{s}}_1\,\abs{f'_t}_\infty+\varepsilon\abs{f'_t}_\infty
		+\varepsilon\abs{f'_s}_\infty +
		\omega_g\left(\sup_{x\in B^\mathrm{c}}\abs{\phi^k_t(x)-\phi^k_{s}(x)}\right).
	\end{align*} 
	Since $f_t' \geq m$ for each $t$ and $t \mapsto f_t'$ is continuous in $L^1$ by
	\Cref{lem:uniformtoL1}, then clearly $t\mapsto 1 / f_t'$ is also $L^1$-continuous, so the first
	and last terms above approach zero as $t \mapsto s$. Thus we find that
	\begin{align*}
		&\phantom{\leq}\,\,\,\int_{S^1}\abs{\mathcal{L}_t F(x) - \mathcal{L}_{s} F(x)}\,dx
		\leq \int_{B^\mathrm{c}} \abs{\mathcal{L}_t F(x) - \mathcal{L}_{s} F(x)}\,dx 
		+ 2\varepsilon\sup_{t\in U}\abs{\mathcal{L}_t F}_{\infty}\\
		&\leq \left(D\, \abs{F}_\infty  (\,\abs{f'_t}_\infty + \abs{f'_{s}}_\infty)
		+ 2\,\sup_{t\in U}\abs{\mathcal{L}_tF}_\infty \right)\varepsilon + o(d_T(t,s)).
	\end{align*} 
	Furthermore, since $m \leq f'_t \leq M$ for each $t \in T$, then it is straightforward to show
	that all of the terms in the coefficient on $\varepsilon$ are finite.
	Since $\varepsilon$ was arbitrary, we can conclude that
	\[
		\lim_{t \to s} \tint_{\!S^1}\abs{\mathcal{L}_t F(x) - \mathcal{L}_{s} F(x)}\,dx = 0
	.\qedhere\]
\end{proof} 

\begin{cor}\label{cor:densityconvergence}
	Suppose that $(f_t)_{t\in T}$ satisfies the conditions of \Cref{main:continuity}.
	Let $\rho_t$ denote the invariant density of $f_t$ for each $t$,
	and suppose that $\rho_t \to \rho$ in $L^1$ as $t \to s$.
	Then $\rho$ is the invariant density for $f_{s}$.
\end{cor} 
\begin{proof}
	We can write
	\[
		\norm{\mathcal{L}_{s} \rho - \rho}_1 \leq \norm{\mathcal{L}_{s}\rho - \mathcal{L}_t\rho}_1 +
	\norm{\mathcal{L}_t\rho - \mathcal{L}_t\rho_t}_1 + \norm{\mathcal{L}_t\rho_t-\rho_t}_1 + 
	\norm{\rho_t- \rho}_1
	.\]
	The first term can be made arbitrarily small by \Cref{lem:strongconvergence}, the second and
	fourth terms can be made arbitrarily small by assumption that $\rho_t \to \rho$ in $L^1$, and the
	third term is $0$.
\end{proof} 

Finally, we will need the following theorem of G\'ora and Boyarsky.
\begin{thm}[{\cite[Theorem 1]{GoraBoyarsky}}]
	Let $(f_t)_{t\in T}$ be a family of piecewise $C^1$, piecewise expanding
	circle maps, not necessarily continuous, satisfying the following conditions.
	\begin{enumerate}
		\item\label{condition1} 
			There is a constant $m>1$ such that $|f_t'(x)|\geq m$ for every $t \in
			T$ and every $x \in S^1$ such that $f_t'(x)$ is defined,
		\item\label{condition2} 
			there is a constant $V>0$ such that $\V|1 / f'_t| \leq V$ for all $t\in T$,
		\item\label{condition3} 
			there is a constant $\delta>0$ such that for all $t\in T$ there is a finite
			partition $\mathcal{K}_t$ consisting of intervals of diameter at least $\delta$ on which
			$f_t$ is one-to-one, and
		\item\label{condition4}
			for any $m>0$ there is a constant $\delta_m>0$ such that diameter of every interval in
			$\mathcal{K}_t^{(m)}=\bigvee_{j=0}^{m-1}f_t^{-j}(\mathcal{K}_t)$ is at least $\delta_m$.
	\end{enumerate}
		Then any $f_t$ admits an invariant density $\rho_t$ such that the set
		$\{\rho_t\}_{t\in T}$ is precompact in $L^1$.
\end{thm}
It is easy to show that this theorem applies to our case. Conditions \eqref{condition1} and
\eqref{condition2} follow by assumption. For condition \eqref{condition3},
we can take each $\mathcal{K}_t$ to be the usual Markov partition given by the preimages
of a fixed point and take $\delta$ to be $1/M$. For condition \eqref{condition4}, 
we can take $\delta_m$ to be $1/M^m$. Thus the invariant
densities $\rho_t$ corresponding to $f_t$ comprise a precompact set in $L^1$.

Suppose that $\rho_t$ does not approach $\rho_s$ in $L^1$ as $t \to s$. Since $(\rho_t)_{t\in T}$ is
precompact, there must be some sequence $t_n \to s$ converging to some other invariant
density $\rho$ with $\rho \neq \rho_s$, which contradicts \Cref{cor:densityconvergence}.
Thus the invariant densities $\rho_t$ converge to $\rho_s$.

The remaining part of the proof is straightforward. First, note that $t\mapsto \log f_t'$
is $L^1$-continuous since $t\mapsto f_t'$ is $L^1$-continuous by \Cref{lem:uniformtoL1}
and $f_t' \geq m$ for each $t$ by assumption. 
We write
\begin{align*}
	\abs{\lambda_{\mathrm{abs}} (f_t) - \lambda_{\mathrm{abs}}(f_s)}
	&\leq \int_{S^1} \log f_t'(x) \abs{\rho_t(x)-\rho_s(x)}\,dx
	+\int_{S^1} \abs{\log f_t'(x) - \log f_s'(x)}\rho_s(x)\,dx.
\end{align*} 
The first term approaches $0$ as  $t \to s$ because $\abs{\log f'_t}_\infty \leq \log M$
for all $t \in T$ and $t\mapsto \rho_t$ is continuous in $L^1$. The second term approaches $0$
because $t \mapsto \log f'_t$ is continuous in $L^1$ and $\rho_s \in L^\infty$ because $\rho_s$ is
equal almost everywhere to a function of bounded variation by \cite{LaY}.

\textbf{Continuity of $\lambda_{\mathrm{mme}}$ and $\lambda_p$.}
Using \Cref{lem:recenter}, throughout the proof we
assume that $f_t(0) = 0$ for each $t \in T$ without any loss of generality.
Since $\lambda_{\mathrm{mme}}$ is just the special case of $\lambda_p$ where all of the $p_i$ are
equal, we just prove continuity of $\lambda_p(f_t)$. Fix a probability vector $p = (p_1,\ldots,p_D)$
with no zero entries. For each $t\in T$, let $\mu_p^t \defeq
\mu_p^{f_t}$ denote the $p$-Bernoulli measure, and let $\lambda_p(t) \defeq \lambda_p(f_t)$.

Given $\omega \in \{0,\ldots,D-1\}^n$, we will let $\omega + 1$ denote the new element of
$\{0,\ldots,D-1\}^n$ that is obtained by adding $1$ to $\omega$ modulo $D^n$, treating
$\omega$ as a natural number represented in base $D$.
For each $t \in T$ and $\omega \in \{0,\ldots,D-1\}^n$, let $x^t_\omega \in
f_t^{-n}(0)$ be the point whose standard coding with respect to $f_t$ is $\omega \overline{0}$, and
let $I^t_\omega = [x^t_\omega, x^t_{\omega + 1})$. Then each $I^t_\omega$ is mapped bijectively onto
$S^1$ by $f_t^n$ for each $\omega \in \{0,\ldots,D-1\}^n$, and
we have
\[
	\mu^t_p(I^t_\omega) = \prod_{i=0}^{n-1}p_{\omega_i + 1} 
.\]

For each $n \geq 1$, let us define $\mu^t_n$ to be the measure
that assigns a scaled-down copy of the Lebesgue measure to each $I^t_\omega$, such
that $\mu^t_n(I^t_\omega) = \mu^t_p(I^t_\omega)$. We let
$\lambda_n(t)\defeq\int\ln f_t'\,d\mu^t_n$. Our goal is to show that $\lambda_n(t)$ is continuous
for each $n$, and that $\lambda_n(t)$ approaches $\lambda_p(t)$ as $n \to \infty$, uniformly in $t$.
    
First we show that $\lambda_n$ approaches $\lambda_p$ uniformly.
Let $I = I^t_\omega$ for some $t \in T$ and $\omega \in \{0,\ldots,D-1\}^n$. We may write
\begin{align*}
	&\quad\,\abs{\int_{\!I}\log f_t'\,d\mu^t_n - \int_{\!I}\log f_t'\,d\mu^t_p} 
	=\abs{\int_{\!I}\left(\tfrac{1}{\mu^t_p(I)}\tint_{\!I}\log f_t'\,d\mu^t_n-\log
	f_t'\right)d\mu^t_p}\\
	&=\abs{\int_{\!I}\left(\tfrac{1}{\mu^t_n(I)}\tint_{\!I}\log f_t'\,d\mu^t_n-\log f_t'\right)d\mu^t_p}
	\leq \int_{I}\abs{\tfrac{1}{\mu^t_n(I)}\tint_{\!I}\log f_t'\,d\mu^t_n-\log f_t'}\,d\mu^t_p \\
	&\leq \Vi{I}(\log f_t') \cdot \mu^t_p(I)\vphantom{\int_I}.
\end{align*} 
Summing over all words $\omega \in \{0,\ldots,D-1\}^n$, we obtain
\[
	\abs{\lambda_n(t)-\lambda_p(t)} \leq \V(\log f_t') \cdot \max_{\omega}\mu^t_p(I^t_\omega) =
	\V(\log f_t') \cdot \max_{i}p_i^n \leq \V f_t' \cdot \max_i p_i^n \leq V \max_i p_i^n
.\]
Since each $p_i$ is strictly less than $1$, we find that $\lambda_n$ approaches $\lambda_p$
uniformly as $n \to \infty$.

Now we show that each $\lambda_n(t)$ is continuous in $t$.
Using the technique in the proof of \cite[Theorem 2.4.6]{KH}, for example,
one can show that if $t$ and $s$ are close, then  since $f_t$ and $f_s$ are uniformly close, the
standard conjugacy $h$ from $f_s$ to $f_t$ must be close to the identity. Since for each
$\omega$ we have $x^t_\omega = h(x^s_\omega)$, this proves that $t\mapsto x^t_\omega$ is
continuous for each fixed $\omega$.

Fix a word $\omega \in \{0,\ldots, D-1\}^n$, and for each $t \in T$ let $I_t = I^t_\omega$.
Then we have
\begin{align*}
	\abs{\int_{I_t}\log f'_t\,d\mu^t_n - \int_{I_s}\log f'_s\,d\mu^s_n} 
	&= \left(\prod_{i=0}^{n-1}p_{\omega_i + 1}\right)\abs{\frac{1}{\abs{I_t}}\int_{I_t}\log f'_t(x)\,dx -
		\frac{1}{\abs{I_s}}\int_{I_s}
	\log f'_s(x)\,dx},
\end{align*} 
and we can estimate
\begin{gather*}
	\quad \abs{\frac{1}{\abs{I_t}}\int_{I_t}\log f'_t(x)\,dx - \frac{1}{\abs{I_s}}\int_{I_s} \log
	f'_s(x)\,dx}\\
	\leq \abs{\frac{1}{\abs{I_t}}-\frac{1}{\abs{I_s}}}\int_{I_t}\log f'_t(x)\,dx
	+\frac{1}{\abs{I_s}}\int_{I_t \triangle I_s}\log f'_t(x)\,dx +
	\frac{1}{\abs{I_s}}\int_{I_s}\abs{\log f'_t(x) - \log f'_s(x)}\,dx.
\end{gather*} 
The first term approaches $0$ as $t \to s$ since $\abs{I_t}$ varies continuously in $t$ and is
bounded below by $M^{-n}$, and since $\log f'_t$ is bounded by $\log M$. The second term
approaches $0$ as $t \to s$ since $\mu_{\mathrm{Leb}}(I_t\triangle I_s)$ approaches $0$ and $\log
f'_t$ is bounded by $\log M$. The third term approaches $0$ since $f'_t$ varies continuously in
$L^1$ by \Cref{lem:uniformtoL1}, and hence so does  $\log f'_t$ since $f'_t \geq m$ for each $t$.
Summing over all words $\omega \in \{0,\ldots,D-1\}^n$,
we obtain $\lim_{t\to s}\abs{\lambda_n(t) - \lambda_n(s)} = 0$, as desired.

\subsection{Smoothing}\label{sec:smoothing}
\begin{definition}\label{def:approxidentity}
	We say that a family $(\theta_\alpha)_{\alpha \in (0,1]} $ of functions from $\R$ to $\R$
	is an \emph{approximate identity} in $L^1$ if $\theta_\alpha$ is a nonnegative function with support
	in $(-\alpha,\alpha)$ and $\int_{\R} \theta_\alpha(x)\,dx = 1$.
\end{definition} 

For the rest of the paper, we fix an approximate identity $(\theta_\alpha)_{\alpha \in (0,1]}$ such
that each $\theta_\alpha$ is smooth and the map $\alpha \mapsto \theta_\alpha$ is continuous in the
$L^1$ norm for $\alpha \in (0,1]$.
An example of such a family is easily found by taking a smooth nonnegative
bump function $\theta_1$ with support in $(-1,1)$ and total area $1$, and defining $\theta_\alpha(x) =
\frac{1}{\alpha}\theta(\frac{x}{\alpha})$ for $\alpha \in (0,1)$.

\begin{definition}\label{def:smoothing}
Let $f$ be an expanding circle map of degree $D$, 
and let $\tilde{f}\colon\mathbb{R}\to\mathbb{R}$ be a continuous
lift of $f$. Then for $\alpha \in (0,1]$ we define $\tilde{f}^\alpha\defeq
\tilde{f}\ast\theta_\alpha$, where $\ast$ denotes convolution, and we define
$f^\alpha : S^1 \to S^1$ by $f^\alpha(x) \defeq \tilde{f}^\alpha(x)\pmod{1}$.
Furthermore, when $\alpha = 0$ then we define $f^\alpha(x) = f(x)$.
\end{definition}

The fact that $f^\alpha$ is a well-defined map on $S^1$ with degree $D$, independent of the choice
of lift, is easy to verify from definitions. See for example \cite[Lemma 3.1]{ErchenkoCircle}.

\begin{lem}\label{lem:smoothing}
	Suppose that $(f_t)_{t \in T}$ is a family of maps satisfying the conditions of
	\Cref{main:continuity}. Then the family
	$(f^\alpha_t)_{(t,\alpha)\in T\times [0,1]}$ defined by \Cref{def:smoothing}
	also satisfies the conditions of \Cref{main:continuity}.
\end{lem} 
\begin{proof}

	To verify \ref{item:a}, first suppose that $(t,\alpha), (t_0,\alpha_0)$ are given, where
	$\alpha,\alpha_0 \in (0,1]$. Choose lifts $\tilde f_{t}, \tilde f_{t_0}$ such that 
	$|\tilde f_{t}(0)- \tilde f_{t_0}(0)| = \abs{f_t(0)-f_{t_0}(0)}$.
	Then $|\tilde f_{t}(x) - \tilde f_{t_0}(x)| = \abs{f_{t}(x) - f_{t_0}(x)}$ for each $x \in
	\R$, provided that $\abs{f_{t}-f_{t_0}}_\infty$ is small enough. We have
	\begin{align*}
		|f_{t}^{\alpha}(x) - f_{t_0}^{\alpha_0}(x)| 
		&\leq \tint |\tilde{f}_{t}(x-r)-\tilde{f}_{t_0}(x-r)|\theta_{\alpha}(r)\,dr + \tint |\tilde
		f_{t_0}(x-r)|\, |\theta_{\alpha}(r)-\theta_{\alpha_0}(r)|\,dr\\
		&\leq \abs{f_{t}-f_{t_0}}_\infty + (2D+1)\norm{\theta_{\alpha}-\theta_{\alpha_0}}_1.
	\end{align*} 
	Since $\theta_\alpha$ varies continuously in $L^1$, and $f_t$ varies continuously in the uniform
	norm by assumption, then this shows continuity of $(t,\alpha) \mapsto f_t^\alpha$ in the uniform norm 
	at the point $(t_0,\alpha_0)$. If instead $\alpha_0 = 0$, then we have
	\begin{align*}
		|f^{\alpha}_{t}(x) - f_{t_0}(x)| 
		&\leq \tint |(\tilde f_t(x-r) - \tilde f_{t_0}(x-r)|\theta_\alpha(r)\,dr + \tint |\tilde
		f_{t_0}(x-r)-\tilde f_{t_0}(x)|\theta_\alpha(r)\,dr\\
		&\leq \abs{f_t-f_{t_0}}_\infty + \omega(\alpha),
	\end{align*} 
	where $\omega$ is the modulus of continuity of $\tilde f_{t_0}$. Again, since $f_t$ varies
	continuously in the uniform norm, then this shows continuity of $(t,\alpha) \mapsto f^\alpha_t$ in the
	uniform norm at the point $(t_0,0)$. Therefore $(f^\alpha_t)_{(t,\alpha)\in T\times [0,1]}$
	satisfies \ref{item:a} of \Cref{main:continuity}.
	
	Before proving \ref{item:b} and \ref{item:c}, let us check first that
	\begin{equation}\label{eq:prime}
		(\tilde f_t \ast \theta_\alpha)'(x) = (\tilde f_t' \ast \theta_\alpha)(x).
	\end{equation} 
	We may write
	\[
		(\tilde f_t \ast \theta_\alpha)'(x) 
		= \lim_{h \to 0}\frac{(\tilde f_t \ast \theta_\alpha)(x+h)-(\tilde f_t \ast \theta_\alpha)(x)}{h}
		= \lim_{h \to 0}\int_\R \frac{\tilde f_t(x+h-r)-\tilde f_t(x-r)}{h}\theta_\alpha(r)\,dr
	.\]
	Since $f_t$ is piecewise $C^1$, for any $\varepsilon > 0$ there exists $B \subseteq \R$ of measure
	at most $\varepsilon$ with
	\[\frac{\tilde f_t(x+h-r)-\tilde f_t(x-r)}{h} \to \tilde f'_t(x-r) \]
	as $h \to 0$, uniformly in $r \in \mathrm{supp}(\theta_\alpha) \setminus B$.
	Letting $K$ be a Lipschitz constant for $f_t$, then
	\begin{align*}
		\tint_{\!B^{\mathrm{c}}} \,\tilde f_t'(x-r)\theta_\alpha(r)\,dr 
		+ K \tint_{\!B}\,\theta_\alpha(r)\,dr
		\leq (\tilde f_t \ast \theta_\alpha)'(x)
		\leq \tint_{\!B^{\mathrm{c}}}\,\tilde f_t'(x-r)\theta_\alpha(r)\,dr
		-K \tint_{\!B}\,\theta_\alpha(r)\,dr,
	\end{align*} 
	and since $\varepsilon > 0$ was arbitrary, we may thus conclude that \eqref{eq:prime} holds.

	Now, suppose that $\alpha \in (0,1]$ and $t \in T$. Then we have
	\[
		(f^\alpha_t)'(x) = (\tilde f_t \ast \theta_\alpha)'(x) = (\tilde f'_t \ast \theta_\alpha)(x)
	,\]
	which is clearly at least $m$ by assumption on the family $(f_t)_{t\in T}$. Hence
	assumption \ref{item:b} of \Cref{main:continuity} holds for the new family,
	with the same value $m$.

	Finally, suppose that $\alpha \in (0,1]$, and let $0 \leq x_0 < \cdots < x_n < 1$.
	Then we have
	\begin{align*}
		&\phantom{=}\,\,\sum_{i=1}^{n}\abs{(f_t^\alpha)'(x_i)-(f_t^\alpha)'(x_{i-1})}
		=\sum_{i=1}^{n}\abs{(\tilde{f}_t\ast \theta_\alpha)'(x_i)-(\tilde{f}_t\ast
		\theta_\alpha)'(x_{i-1})}\\
		&= \sum_{i=1}^{n}\abs{(\tilde{f}_t'\ast \theta_\alpha)(x_i)-(\tilde{f}_t'
			\ast \theta_\alpha)(x_{i-1})}
		\leq \int_\R\sum_{i=1}^{n}\abs{\tilde{f}_t'(x_i-r)-\tilde{f}_t'(x_{i-1}-r)}\theta_\alpha(r)\,dr\\
		&\leq \Vi{(-\alpha,1+\alpha)}(\tilde f_t') \leq 2V.
	\end{align*} 
	Adding in the term $\abs{(f_t^\alpha)'(x_0) - (f_t^\alpha)'(x_n)}$, we can conclude
	that $\V(f_t^\alpha)' \leq 4V$. Since $\V(f_t^0)' \leq V$ by assumption,
	then $(f^\alpha_t)_{(t,\alpha)\in T\times [0,1]}$
	hence satisfies \ref{item:c} of \Cref{main:continuity}.
\end{proof} 

\section{\texorpdfstring{Partial flexibility of the quadruplet
	$(\underline{\lambda},\lambda_{\mathrm{abs}},\lambda_{\mathrm{mme}},\overline{\lambda})$}
	{Partial flexibility of a quadruplet of exponents}
}\label{sec:AabBflex}
In this section, we prove \Cref{thmx.AabBflex}.
For each positive integer $D > 1$, we start with the family of continuous
expanding piecewise linear circle maps $f(x; n, u; k, v)$ with $n, k > 2$ and $u,v \in [D^{-1},1)$
defined in \cite{ErchenkoCircle} by
\[
	f(x;n,u;k,v) = 
	\begin{cases}
		\frac{1}{u}x, & x\in [0, D^{-n}u), \\
		\frac{D-1}{1-u}x + \left(D^{-n} - \frac{D^{-n}u(D-1)}{1-u}\right), & x\in [D^{-n}u,
		D^{-n}), \\
		\frac{D-1}{1-v}x + (D^{-1} - D^{-k})\left(D - \frac{D-1}{1-v}\right), & x\in [D^{-1} -
		D^{-k}, D^{-1} - D^{-k}v), \\
		\frac{1}{v}x + \left(1 - \frac{1}{Dv}\right), & x\in [D^{-1} - D^{-k}v, D^{-1}), \\
		Dx \pmod{1}, & \text{otherwise}. \\
\end{cases}\]
Our goal will be to add a few small kinks in the graph to alter the values of
$\overline{\lambda}$ and $\underline{\lambda}$ without changing the values of
$\lambda_{\mathrm{abs}}$ and $\lambda_{\mathrm{mme}}$ too much, and then correct these
alterations by using a fact employed in \cite{ErchenkoCircle} that there is no retraction
of a square onto its boundary.

Fix $\hat{N}, \hat{K} \geq 2$ which we will choose later, 
define $f_{u,v}(x) = f(x; \hat{N}, u; \hat{K}, v)$, and let
\[
	\lambda_{\mathrm{abs}}(u,v) \defeq \lambda_{\mathrm{abs}}(f_{u,v}),
	\quad \lambda_{\mathrm{mme}}(u,v) \defeq \lambda_{\mathrm{mme}}(f_{u,v})
.\]
We also suppose that we have fixed $\hat{u}, \hat{v} \in (D^{-1},1)$ and restrict $(u,v)$ to
only vary inside of $[D^{-1},\hat{u}]\times [D^{-1},\hat{v}]$.
Finally, we suppose $m$ and $M$ are any numbers satisfying
\[
	M > \sup_{u,v,x}f_{u,v}'(x)
	=\max\left\{\tfrac{D-1}{\hat{u}-1}, \tfrac{D-1}{\hat{v}-1}\right\},
	\qquad 1 < m < \inf_{u,v,x}f_{u,v}'(x)
	=\min\left\{\tfrac{1}{\hat{u}}, \tfrac{1}{\hat{v}}\right\}
,\]
where the supremum and infimum are taken over $x \in S^1$, $u \in [D^{-1},\hat{u}]$, and $v \in
[D^{-1},\hat{v}]$.

First choose distinct periodic orbits, say
$(p^1, p^2)$ and $(q^1, q^2, q^3)$, of $E_D = f_{D^{-1},D^{-1}}$.
For each $(u,v)\in[D^{-1},\hat{u}]\times [D^{-1},\hat{v}]$, we let
$p_{u,v}^i = h_{u,v}(p^i)$, $q_{u,v}^i = h_{u,v}(q^i)$, where $h_{u,v}$ is the standard conjugacy
from $E_D$ to $f_{u,v}$. Note that $(p_{u,v}^i)_i$ and $(q_{u,v}^i)_i$
are periodic orbits of $f_{u,v}$. Moreover, the maps $f_{u,v}$ vary continuously in the uniform norm,
so it follows from techniques in the proof of \cite[Theorem 2.4.6]{KH}
that $h_{u,v}$ also varies continuously in the uniform norm.
In particular, $p_{u,v}^i$ and $q_{u,v}^i$ are continuous in $u,v$.

For each $u,v$, let $S_{u,v}$ be the set containing $(p^i_{u,v})_i$, $(q^i_{u,v})_i$,
and the points where $f_{u,v}$ is not differentiable. Note that none of the points $p^i$ or $q^i$
themselves are places where $f_{u,v}$ is non-differentiable, since all of the points of
non-differentiability of $f_{u,v}$ are mapped to the fixed point $0$ by some iterate of $f_{u,v}$.
Furthermore, because of the way that $f_{u,v}$ is defined, all of its non-differentiable points vary
continuously in $u,v$ and never collapse into one another.
Since $[D^{-1},\hat{u}]\times [D^{-1},\hat{v}]$ is
compact, we can therefore fix $\overline{\delta} > 0$ such that the
$2\overline{\delta}$-neighborhoods of points in $S_{u,v}$ are disjoint for all $u,v \in
[D^{-1},\hat{u}]\times[D^{-1},\hat{v}]$.

For $(u,v,\delta)\in[D^{-1},\hat{u}]\times [D^{-1},\hat{v}]\times[0,\overline{\delta})$,
we define a piecewise linear circle map $f_{u,v,\delta}$ by requiring $f_{u,v,\delta}$ to be a
continuous function such that $f_{u,v,\delta}(0)=0$ and
\[
	f'_{u,v,\delta}(x) = \begin{cases}
    M, & x\in(p^i_{u,v}-\delta,p^i_{u,v}+\delta), \\
    (f'(p^i_{u,v})\overline{\delta}-M\delta)/(\overline{\delta}-\delta),
			 & x\in(p^i_{u,v}-\overline{\delta},p^i_{u,v}-\delta), \\
    (f'(p^i_{u,v})\overline{\delta}-M\delta)/(\overline{\delta}-\delta),
			 & x\in(p^i_{u,v}+\delta,p^i_{u,v}+\overline{\delta}), \\
    m, 
			 & x\in(q^i_{u,v}-\delta,q^i_{u,v}+\delta), \\
    (f'(q^i_{u,v})\overline{\delta}-m\delta)/(\overline{\delta}-\delta),
			 & x\in(q^i_{u,v}-\overline{\delta},q^i_{u,v}-\delta), \\
    (f'(q^i_{u,v})\overline{\delta}-m\delta)/(\overline{\delta}-\delta),
			 & x\in(q^i_{u,v}+\delta,q^i_{u,v}+\overline{\delta}), \\
		f'_{u,v}(x), &\text{otherwise}.
\end{cases}
\]
This function is defined so that it matches $f_{u,v}$ outside the $\overline{\delta}$-neighborhoods
of the periodic orbits $(p^i_{u,v})_i$, $(q^i_{u,v})_i$,
and in the $\delta$-neighborhoods of these two orbits it has slopes $M$ and $m$, respectively.
Outside the $\delta$-neighborhood and inside the $\overline{\delta}$-neighborhood, it has whatever
constant slope is necessary to ensure that it is continuous. It is clear that the maps
$f_{u,v,\delta}$ arising from such a construction vary continuously in the uniform norm for
$(u,v,\delta) \in [D^{-1},\hat{u}]\times [D^{-1},\hat{v}] \times [0,\overline{\delta})$.

Now, we choose $\hat\delta \in (0,\overline{\delta})$ such that
\[
	((\inf f'_{u,v})\overline{\delta}-M\hat\delta)/(\overline\delta-\hat\delta)>m, 
	\quad ((\sup f'_{u,v})\overline{\delta}-m\hat\delta)/(\overline\delta-\hat\delta)<M
.\]
Provided that $\delta\leq\hat{\delta}$,
the map $f_{u,v,\delta}$ will be expanding with derivatives bounded
between $m$ and $M$. We restrict the family $f_{u,v,\delta}$ to
$(u,v,\delta)\in[D^{-1},\hat{u}]\times [D^{-1},\hat{v}]\times[0,\hat{\delta}]$.

The maps $f_{u,v,\delta}$ clearly vary continuously in the uniform norm by construction. The
derivatives $f'_{u,v,\delta}$ are uniformly bounded below by $m$, and they have uniformly bounded
variation since they have a uniform number of discontinuities and are uniformly bounded between $m$ and
$M$. Therefore the conditions of \Cref{main:continuity} hold for this family.

Now let us define smoothed maps $f^\alpha_{u,v,\delta}$ of the maps $f_{u,v,\delta}$ according to
\Cref{sec:smoothing}. 
By \Cref{lem:smoothing}, this new family of maps, with $\alpha$ jointly
varying in $[0,1]$ with the other parameters, still
satisfies the conditions of \Cref{main:continuity}. In particular, this means that the functions
\[
	\lambda_{\mathrm{abs}}(u,v,\delta,\alpha) = \lambda_{\mathrm{abs}}(f^\alpha_{u,v,\delta}),
	\quad \lambda_{\mathrm{mme}}(u,v,\delta,\alpha) = \lambda_{\mathrm{mme}}(f^\alpha_{u,v,\delta})
\]
are jointly continuous in $u,v,\delta,\alpha$.
Note that $f^0_{u,v,0}$ is just the original map $f_{u,v}$, so we have
\[
	\lambda_{\mathrm{abs}}(u,v,0,0) = \lambda_{\mathrm{abs}}(u,v),
	\quad \lambda_{\mathrm{mme}}(u,v,0,0) = \lambda_{\mathrm{mme}}(u,v)
.\]
\begin{proof}[Proof of \Cref{thmx.AabBflex}]
Choose $\varepsilon$ such that 
\[
	0 < a-\varepsilon < a < a+\varepsilon < \log D < b-\varepsilon < b < b+\varepsilon
.\]
From the proof of \cite[Theorem 2.5]{ErchenkoCircle}, 
there are $\hat{N}, \hat{K} \geq 2$ and $\hat{u}, \hat{v} \in [D^{-1},1)$ such that
\begin{enumerate}
	\item For any $u\in [D^{-1}, \hat{u}]$, we have $\lambda_{\mathrm{mme}}(u,D^{-1}) \leq
		b-\varepsilon$.
	\item For any $u\in [D^{-1}, \hat{u}]$, we have $\lambda_{\mathrm{mme}}(u,\hat{v}) \geq
		b+\varepsilon$.
	\item For any $v\in [D^{-1}, \hat{v}]$, we have $\lambda_{\mathrm{abs}}(D^{-1},v) \geq
		a+\varepsilon$.
	\item For any $v\in [D^{-1}, \hat{v}]$, we have $\lambda_{\mathrm{abs}}(\hat{u},v) \leq
		a-\varepsilon$.
\end{enumerate}
We define
\[
	\hat{A} = \log\min\left\{\tfrac{1}{\hat{u}}, \tfrac{1}{\hat{v}}\right\},
	\quad \hat{B} = \log\max\left\{\tfrac{D-1}{\hat{u}-1}, \tfrac{D-1}{\hat{v}-1}\right\}
.\]
Choose any $A<\hat{A}$ and $B>\hat{B}$, and fix $m = e^A$, $M = e^B$. Then for all of these choices of
$\hat{N}$, $\hat{K}$, $\hat{u}$, $\hat{v}$, $m$, and $M$, we define a family $f^\alpha_{u,v,\delta}$
as before.

As $(\delta,\alpha)$ tends to $(0,0)$, then
$\lambda_{\mathrm{abs}}(u,v,\delta,\alpha)$ and $\lambda_{\mathrm{mme}}(u,v,\delta,\alpha)$ 
converge to $\lambda_{\mathrm{abs}}(u,v)$ and $\lambda_{\mathrm{mme}}(u,v)$ uniformly in $u,v \in
[D^{-1},\hat{u}]\times [D^{-1},\hat{v}]$. This is because $[D^{-1},\hat{u}]\times [D^{-1},\hat{v}]$
is compact, and $\lambda_{\mathrm{abs}}(u,v,\delta,\alpha)$ and
$\lambda_{\mathrm{mme}}(u,v,\delta,\alpha)$ are jointly continuous. In particular,
for any small enough $\delta$ and $\alpha$, we have
\begin{enumerate}
	\item For any $u\in [D^{-1}, \hat{u}]$ we have
		$\lambda_{\mathrm{mme}}(u,D^{-1},\delta,\alpha) \leq b-\frac{\varepsilon}{2}$.
	\item For any $u\in [D^{-1}, \hat{u}]$ we have
		$\lambda_{\mathrm{mme}}(u,\hat{v},\delta,\alpha) \geq b+\frac{\varepsilon}{2}$.
	\item For any $v\in [D^{-1}, \hat{v}]$ we have
		$\lambda_{\mathrm{abs}}(D^{-1},v,\delta,\alpha) \geq a+\frac{\varepsilon}{2}$.
	\item For any $v\in [D^{-1}, \hat{v}]$ we have
		$\lambda_{\mathrm{abs}}(\hat{u},v,\delta,\alpha) \leq a-\frac{\varepsilon}{2}$.
\end{enumerate}
We fix values $\delta_0 > 0$ and $\alpha_0 > 0$ of $\delta$ and $\alpha$ that satisfy the above.
Define
\[
	F(u,v) = (\lambda_\mathrm{abs}(u,v,\delta,\alpha),\lambda_p(u,v,\delta,\alpha))
.\]
Note that the above conditions guarantee that the map $F$ sends the
boundary of $[D^{-1},\hat{u}]\times [D^{-1},\hat{v}]$ to a curve with nonzero winding number about
the point $(a,b)$. This is because the restriction of $F$
to any side of the rectangle $[D^{-1},\hat{u}]\times[D^{-1},\hat{v}]$ can be homotoped
inside of a half-plane that does not contain $(a,b)$, keeping endpoints fixed,
so that its image is a straight line.

Let $p_{u,v,\delta,\alpha}^i, q_{u,v,\delta,\alpha}^i$ denote the corresponding periodic points of
$f^\alpha_{u,v,\delta}$ close to $p_{u,v}^i, q_{u,v}^i$. By definition of the maps
$f_{u,v,\delta}$, we have $p^i_{u,v,\delta,0} = p^i_{u,v}$ and $q^i_{u,v,\delta,0} =
q^i_{u,v}$. Since these vary continuously, by decreasing $\alpha_0$ if necessary, we can assume
that $0 < \alpha_0 < \frac{1}{2}\delta_0$ and
\[
	\abs{p^i_{u,v,\delta_0,\alpha_0} -  p^i_{u,v}} < \tfrac{1}{2}\delta_0, \quad
	\abs{q^i_{u,v,\delta_0,\alpha_0} - q^i_{u,v}} < \tfrac{1}{2}\delta_0
.\]

Since the boundary of the rectangle $[D^{-1},\hat{u}]\times[D^{-1},\hat{v}]$ is mapped by $F$ to a
curve with nonzero winding number around $(a,b)$, then there must
exist $(u_0, v_0)\in [D^{-1},\hat{u}]\times [D^{-1},\hat{v}]$ such that $F(u_0,v_0) = (a,b)$, i.e.\
we have
\[
	\lambda_{\mathrm{abs}}(f^{\alpha_0}_{u_0,v_0,\delta_0}) 
	= \lambda_{\mathrm{abs}}(u_0,v_0,\delta_0,\alpha_0) = a, \\
	\quad \lambda_{\mathrm{mme}}(f^{\alpha_0}_{u_0,v_0,\delta_0})
	=  \lambda_{\mathrm{mme}}(u_0,v_0,\delta_0,\alpha_0) = b.
\] 
We claim that we have
$\overline{\lambda}(f^{\alpha_0}_{u_0,v_0,\delta_0}) = B$ and
$\underline{\lambda}(f^{\alpha_0}_{u_0,v_0,\delta_0}) = A$ as well.

To see this, first note that by construction we have $e^A = m \leq (f_{u_0,v_0,\delta_0})' \leq M =
e^B$, and hence the same is true for the smoothed maps $f^\alpha_{u_0,v_0,\delta_0}$ by definition.
Hence we have
\[
	A \leq \underline{\lambda}(f^{\alpha_0}_{u_0,v_0,\delta_0}),
	\quad \overline{\lambda}(f^{\alpha_0}_{u_0,v_0,\delta_0}) \leq B
.\]
To show that these are in fact equalities, consider the measures
\begin{align*}
\overline{\mu} &=
\frac{1}{2}\delta_{p_{u_0,v_0,\delta_0,\alpha_0}^1}
+\frac{1}{2}\delta_{p_{u_0,v_0,\delta_0,\alpha_0}^2},\\
\underline{\mu} &= \frac{1}{3}\delta_{q_{u_0,v_0,\delta_0,\alpha_0}^1}
+\frac{1}{3}\delta_{q_{u_0,v_0,\delta_0,\alpha_0}^2}
+\frac{1}{3}\delta_{q_{u_0,v_0,\delta_0,\alpha_0}^3}
\end{align*}
concentrated on the periodic orbits $(p_{u_0,v_0,\delta_0,\alpha_0}^i)_i$ and
$(q_{u_0,v_0,\delta_0,\alpha_0}^i)_i$ of $f^{\alpha_0}_{u_0,v_0,\delta_0}$. Since $\alpha_0$ was
chosen sufficiently small, then 
we know that $f'_{u_0,v_0,\delta_0}$ is equal to $M$ in the $\alpha_0$-neighborhood of
each $p^i_{u_0,v_0,\delta_0,\alpha_0}$, and it is equal to $m$ in the $\alpha_0$-neighborhood of
each $q^i_{u_0,v_0,\delta_0,\alpha_0}$. By definition of the convolution, this implies that for each
$i$ we have
\[
	(f^{\alpha_0}_{u_0,v_0,\delta_0})'(p^i_{u_0,v_0,\delta_0,\alpha_0}) = M,
	\quad 
	(f^{\alpha_0}_{u_0,v_0,\delta_0})'(q^i_{u_0,v_0,\delta_0,\alpha_0}) = m,
.\]
By an easy calculation, we therefore have
$\lambda(\underline{\mu},f^{\alpha_0}_{u_0,v_0,\delta_0}) = A$
and $\lambda(\overline{\mu},f^{\alpha_0}_{u_0,v_0,\delta_0}) = B$.
\end{proof}

\section{Flexibility of \texorpdfstring{$p$}{p}-weighted invariants}\label{sec:p}
In this section, we prove \Cref{thmx:p}.
Fix a probability vector $p = (p_1,\ldots,p_D)$ with no zero entries, and
let $m$ be an index such that $p_m=\min_i p_i$.

In analogy with \cite{ErchenkoCircle}, we will modify the starting map $E_p$ by introducing a
so-called ``speed-up" and a ``slow-down."
The speed-up will remain in the same place as in \cite{ErchenkoCircle},
adapted to fit the map $E_p$. However, the location of the slow-down must be changed, since
$\mu_{\mathrm{abs}}$ assigns a large measure to the slow-down region, and we want this
concentration to occur wherever the potential $\varphi_p$ is at its minimum $\log p_m$. Let
$s_i \defeq p_1 + \cdots + p_i$. Inside of the domain $[s_{i-1},s_i)$ of the $i$\textsuperscript{th}
branch of $E_p$, except for $i = D$, there is a unique fixed point which we denote $b_i$. It has
the formula $b_i \defeq \frac{s_{i-1}}{1-p_i}$. If $m \neq D$, then we will introduce the slow-down
in between the fixed point and a point to the right of it which has standard coding
$(m-1)^n m \overline{(m-1)}$, where $n$ is an integer greater than $2$.
Precisely, this point is located at $b_m + C_n$, where
\[
	C_n \defeq p_m^{n-1}(b_m(p_{m+1}-p_m)+p_m)
.\]
The case $m=D$ we will handle separately. 

\begin{figure}
    \centering
    \includegraphics[width=0.7\linewidth]{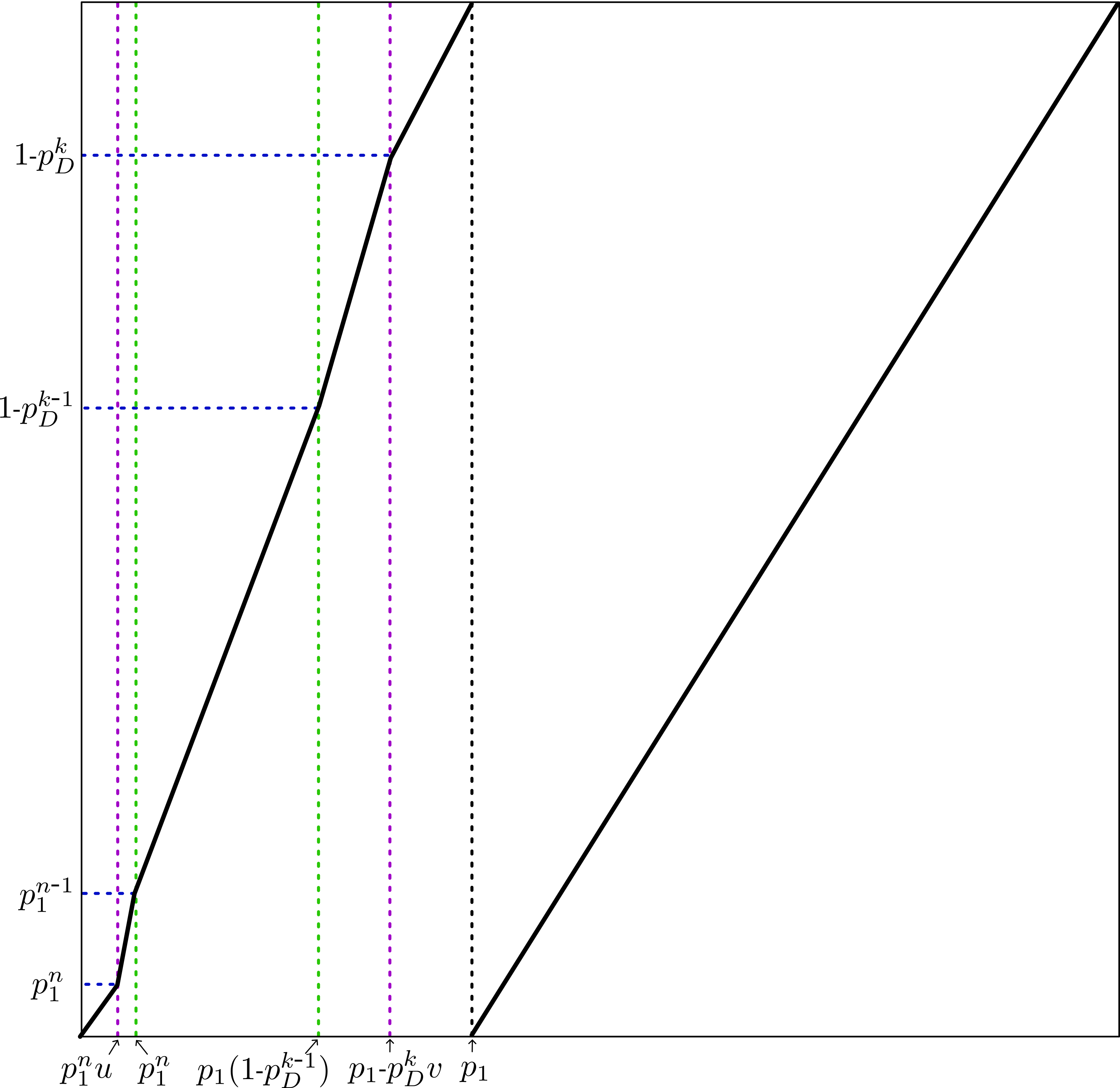}
    \caption{A $p$-SUSD map for $D=2$ and $m=1$}
    \label{fig:gpmap}
\end{figure}

Let us define these modified maps more precisely. Given integers $n,k > 2$,
$u \in [p_m, 1)$, and $v \in [p_1, p_1p_D^{-1})$, we define the
\emph{$p$-SUSD circle map} $\g(x;n,u;k,v)$ in the following way. 
If $1 \leq m \leq D-1$, then we define
\[
	\g(x;n,u;k,v) \defeq \begin{cases}
		\frac{1-p_D}{p_1-p_Dv}x+(1-p_D^{k-1})\left(1-p_1\frac{1-p_D}{p_1-p_Dv}\right),
		& x\in [p_1-p_1p_D^{k-1},p_1-p_D^kv),\\
		\frac{1}{v}x+\left(1-\frac{p_1}{v}\right),
		& x\in [p_1-p_D^kv, p_1),\\
		\frac{1}{u}(x-b_m)+b_m,
		& x\in [b_m, b_m + C_n u),\\
		\frac{1-p_m}{p_m(1-u)}(x-b_m-C_n)
		+b_m+p_m^{-1}C_n,
		& x\in [b_m+C_n u,b_m+C_{n}),\\
		E_p(x), & \text{otherwise}.
	\end{cases}
\]
If $m=D$, then we let $\g(x;n,u;k,v)=1-g_{p'}(1-x;n,u;k,v)$, where $p'=(p_D,p_{D-1},\dots,p_1)$.
Note that $[p_1-p_1p_D^{k-1},p_1)$ and $[b_m,b_m+C_n)$ are disjoint, even if $m=1$, so the function
$g_p$ is well-defined. See \Cref{fig:gpmap} for a picture in this case.

\begin{lem}
	If
    \[((\lambda_{\mathrm{abs}}+\tint \varphi_{p'} \,d \mu_{\mathrm{abs}})(g_{p'}(x;n,u;k,v)),(\lambda_{p'}+\tint \varphi_{p'} \,d \mu_{p'})(g_{p'}(x;n,u;k,v)))=(a,b),\]
    then
    \[((\lambda_{\mathrm{abs}}+\tint \varphi_{p} \,d \mu_{\mathrm{abs}})(\g(x;n,u;k,v)),(\lambda_{p}+\tint \varphi_{p} \,d \mu_{p})(\g(x;n,u;k,v)))=(a,b).\]
    As a result, we may assume that $m\neq D$ without loss of generality.
\end{lem}

\begin{proof}
	Fix the parameters $n,u,k,v$, and let $\g(x) = \g(x;n,u;k,v)$, $g_{p'}(x) =
	g_{p'}(x;n,u;k,v)$. Let $\mu_{\mathrm{abs}}$ and $\mu_{\mathrm{abs}}'$ denote the unique 
	absolutely continuous invariant measures for $\g$ and $g_{p'}$, respectively.
	Note that for any measurable $A\subseteq [0,1]$, we have
	\[
		\mu_{\mathrm{abs}}(1-g_{p'}^{-1}(A)) = \mu_{\mathrm{abs}}(\g^{-1}(1-A))
		=\mu_{\mathrm{abs}}(1-A).
	\]
	Since $\mu_{\mathrm{abs}}'$ is the unique $g_{p'}$-invariant absolutely continuous measure,
	it follows that $\mu_{\mathrm{abs}}'(A) = \mu_{\mathrm{abs}}(1-A)$
	for every measurable $A$. It is also straightforward to check from the definitions that
	$\mu_{p'}^{g_{p'}}(A) = \mu_{p}^{\g}(1-A)$, $\varphi_{p'}^{g_{p'}}(x)=\varphi_p^{\g}(1-x)$, and
	$\log g_{p'}'(x) = \log \g'(1-x)$, and so
	\begin{gather*}
		(\lambda_{\mathrm{abs}}+\tint \varphi_{p'} \,d \mu_{\mathrm{abs}})(g_{p'}) =
		(\lambda_{\mathrm{abs}}+\tint \varphi_{p} \,d \mu_{\mathrm{abs}})(\g),\\
		(\lambda_{p'}+\tint \varphi_{p'} \,d \mu_{p'})(g_{p'})
		=(\lambda_{p}+\tint \varphi_{p} \,d \mu_{\mathrm{abs}})(\g).\qedhere
	\end{gather*} 
\end{proof}

From now on, we assume that $m\neq D$. Our proof follows the proofs in \cite{ErchenkoCircle}
closely.

\begin{lem}[{c.f.\ \cite[Lemma 2.2]{ErchenkoCircle}}]\label{lem2equiv}
	The absolutely continuous invariant probability measure
	$\mu_{\mathrm{abs}}$ for a $p$-SUSD circle map $\g(x;n,u;k,v)$ has density $\rho(x; n, u; k , v)$
	given by
	\begin{align*}
		\rho(x; n, u; k , v)
		&=A \frac {1-u}{1-p_m}\chi_{\left( 0,b_m 
		\right) \cup \left( b_m+C_{n}, 1 - p_D^k \right)}(x) +A \chi_{(b_m,b_m+C_n)}(x)\\
		&\qquad +A \frac{1-u}{1-p_m} \left( 1 + \frac{v-p_1}{1-p_D} \right)
		\chi_{(1-p_D^k, 1)}(x),
	\end{align*} 
	where 
	\[
		A =\frac{(1-p_m)(1-p_D)}{C_n(u-p_m)(1-p_D) + (1-u)\left(1-p_D -p_1p_D^k+p_D^kv\right)}.
	.\]
\end{lem}

\begin{proof}
We fix the parameters $ n, u, k , v$ and let $\g(x) = \g(x;n,u;k,v)$, $\rho(x) = \rho(x;n,u;k,v)$.
Recall that $\rho$ satisfies
\begin{equation}\label{eq.rhoreq}
	\rho(x)= \sum_{y \in \g^{-1}(x)} \frac{\rho(y)}{\g'(y)}.
\end{equation} 
We define the intervals
\begin{gather*}
	I_m'=\left( s_{m-1}, b_m\right), \quad I_m''=\left( b_m , b_m + C_{n} \right)\\
	I_m'''=\left( b_m+C_{n}, b_m + p_m^{-1}C_{n} \right), \quad
	I_m''''= \left(b_m + p_m^{-1}C_n, s_m \right),\\
	I_D'=(1-p_D, 1-p_D^{k-1}), \quad I_D''=(1-p_D^{k-1}, 1-p_D^{k}), \quad I_D'''=(1-p_D^{k}, 1),\\
	I_j=\left( s_{j-1}, s_j\right) \text{ for }  j \in \{1,\ldots,D-1\}\setminus m
\end{gather*} 
We will find the invariant density $\rho$ in the following form:
\begin{align*}
	\rho(x)
	&=a'_m\chi_{I_m'}(x)+a_m''\chi_{I_m''} (x)+a_m'''\chi_{I_m'''}(x)+a_m''''\chi_{I_m''''}(x)\\
	&\quad+a_D' \chi_{I_D'} (x)+a_D'' \chi_{I_D''}(x)+a_D''' \chi_{I_D'''}(x) + \sum_{j\in
	\{1,\ldots,D-1\}\setminus m} a_j \chi_{I_j} (x).
\end{align*} 
In order to guarantee that $\rho(x)$ satisfies \eqref{eq.rhoreq},
it is equivalent that the following relations hold, depending on where $x$ lies.

\begin{enumerate}[label=(\alph*)]
	\item If $x \in I_m''$, we have that 
		$a_m''=a_m''u+\sum_{j=1}^{m-1} a_jp_j+\sum_{j=m+1}^{D-1} a_jp_j+a_D'p_D$.
		This yields $a_m''(1-u)=\sum_{j=1}^{m-1} a_jp_j+\sum_{j=m+1}^{D-1} a_jp_j+a_D'p_D$.
	\item  If $x \in I_m'''$, we have that 
		$a_m'''=a_m''\left( \frac{p_m(1-u)}{1-p_m}\right)
		+\sum_{j=1}^{m-1} a_jp_j+\sum_{j=m+1}^{D-1} a_jp_j+a_D'p_D$.
		After applying (a), we obtain $a_m'''=a_m''\frac {1-u}{1-p_m}$.
	\item\label{item:intervalc} If $x \in I_m''''$, we have that $a_m''''= a_m'''p_m+\sum_{j=1}^{m-1}
		a_jp_j+\sum_{j=m+1}^{D-1} a_jp_j+a_D'p_D$ and 
		$a_m''''= a_m''''p_m+\sum_{j=1}^{m-1} a_jp_j+\sum_{j=m+1}^{D-1} a_jp_j+a_D'p_D$,
		which becomes $a_m''''=a_m'''=a_m''\frac {1-u}{1-p_m}$.
	\item\label{item:intervald}  If $x \in I_j$, $j\neq m,D$, then we have
		$a_j=a_m''''p_m+\sum_{j=1}^{m-1} a_jp_j+\sum_{j=m+1}^{D-1} a_jp_j+a_D'p_D$ and 
		$a_j= a_m'p_m+\sum_{j=1}^{m-1} a_jp_j+\sum_{j=m+1}^{D-1} a_jp_j+a_D'p_D$, so by
		\ref{item:intervalc} this reduces
		to $a_j=a''_m \frac{1-u}{1-p_m}$ and $a_m'=a_m''''=a''_m \frac{1-u}{1-p_m}$.
	\item If $x \in I_D'$, we have that 
		$a_D'=a_m''''p_m+\sum_{j=1}^{m-1} a_jp_j+\sum_{j=m+1}^{D-1} a_jp_j+a_D'p_D$
		and we have $a_D'=a_m''''p_m+\sum_{j=1}^{m-1} a_jp_j+\sum_{j=m+1}^{D-1} a_jp_j+a_D''p_D$,
		which by \ref{item:intervalc} reduces down to $a_D'=a_m''''=a''_m \frac{1-u}{1-p_m}$
		and $a_D''=a_D'=a''_m \frac{1-u}{1-p_m}$.
	\item\label{item:intervalf} If $x \in I_D'''$, we have that
		$a_D'''=a_m''''p_m+a_1v+\sum_{j=2}^{m-1}a_jp_j+\sum_{j=m+1}^{D-1}a_jp_j +a_D'''p_D$.
		We apply \ref{item:intervalc} and \ref{item:intervald} to reduce this to
		$a_D'''=a_m''\left(\frac{1-u}{1-p_m}\right)\left(1+\frac{v-p_1}{1-p_D}\right)$.
	\item If $x \in I_m'$, we need $a_m' =
		a_m'p_m+\sum_{j=1}^{m-1}a_jp_j+\sum_{j=m+1}^{D-1}a_jp_j+a_D'p_D$. Note that this equation is
		redundant, since the left side is $a_j$ by \ref{item:intervald}, which we already know is $a_m'$.
	\item If $x \in I_D''$, we need $a_D'' =  a''''_m p_m +\frac{p_1-p_Dv}{1-p_D} a_1+
		\sum_{j=2}^{m-1}a_jp_j + \sum_{j=m+1}^{D-1}a_jp_j + a_D'''p_D$. This is 
		redundant: the right side is
		$a'''_D-a_1v+\frac{p_1-p_Dv}{1-p_D}a_1 =
		a_1\left(1+\frac{v-p_1}{1-p_D}-v+\frac{p_1-p_Dv}{1-p_D}\right) =a_1$
		by \ref{item:intervalf}, and we already know that $a_D'' =a_1$.
\end{enumerate}
Finally, to ensure that $\mu_{\mathrm{abs}}(S^1) = 1$, we need
\[
a_m'' \left( \frac {1-u}{1-p_m} (1-C_{n}-p_D^k)  +C_{n}
+ \frac{1-u}{1-p_m}\left(1 + \frac{v-p_1}{1-p_D} \right)p_D^k\right) =1
,\]
and hence
\begin{align*}
	a_m''&=\frac{1}{ \frac {1-u}{1-p_m} (1-C_n-p_D^k)  +C_n+ \frac{1-u}{ 1-p_m}
	\left(1 + \frac{v-p_1}{1-p_D} \right)p_D^k}\\
			 &=\frac{(1-p_m)(1-p_D)}{C_n(u-p_m)(1-p_D) + (1-u)\left(1-p_D -p_1p_D^k+p_D^kv\right)}.
\end{align*} 
Setting $A=a_m''$ and using the above relations, we obtain the desired formula for $\rho(x)$.  
\end{proof}

\begin{cor}[{c.f.\ \cite[Corollary 1]{ErchenkoCircle}}]\label{cor1equiv}
	Let $A$ be defined as in \Cref{lem2equiv}. Then we have
	\begin{multline*}
		\left( \lambda_{\mathrm{abs}}+\tint\varphi_p\,d\mu_{\mathrm{abs}} \right) (\g(x; n, u; k , v))=A
		\,C_{n} \left(  u \log \frac{p_m}{u}+ (1-u) \log \frac{1-p_m}{1-u} \right)  \\
		+A\,\frac{1-u}{1-p_m}p_D^{k-1}p_1\left( (1-p_Dp_1^{-1}v) \log \frac{1-p_D}{1-p_Dp_1^{-1}v}
			+p_Dp_1^{-1}v \log \frac{p_1}{v}\right).
	\end{multline*}
\end{cor}

\begin{cor}[{c.f.\ \cite[Corollary 2]{ErchenkoCircle}}]\label{cor2equiv}
    Fix $u\in [p_m,1)$ and $n \geq 2$, and let
		\[{h}(x;k,v)=\g(x; n, u; k , v).\]
    Then $h(x;k,p_1)$ is independent of $k$, and as $k\to \infty$, uniformly in $v$, we have
    \[
			(\lambda_{\mathrm{abs}}
			+\tint \varphi_p\,d\mu_{\mathrm{abs}})(h(x;k,v))-(\lambda_{\mathrm{abs}}
			+\tint \varphi_p\,d\mu_{\mathrm{abs}})(h(x;k,p_1))\to 0.
		\]
\end{cor}
\begin{proof}
	For $x$ in the interval $[p_1-p_1p_D^{k-1},1]$, we have $h(x;k,p_1)=p_1^{-1}x$,
	which is independent of $k$, and by construction $h(x;k,p_1)$ is independent of $k$ on all other
	intervals. By \Cref{cor1equiv}, we have
	\[
		\left( \lambda_{\mathrm{abs}}+\tint\varphi_p\,d\mu_{\mathrm{abs}} \right) (h(x;k,v))
		=A(v)B+ A(v) \alpha(v)
	,\]
	where
	\[
		A(v)= \frac{(1-p_m)(1-p_D)}{C_n(u-p_m)(1-p_D) + (1-u)\left(1-p_D - p_D^kp_1 + p_D^kv\right)}
	,\]
	\vspace{2ex}
	\[
		B=C_{n} \left( u \log \tfrac{p_m}{u}+ (1-u) \log \tfrac{1-p_m}{1-u}\right)
	,\] 
	\vspace{1ex}
	\[
		\alpha(v)=\tfrac{1-u}{1-p_m}p_D^{k-1}p_1\left( (1-p_Dp_1^{-1}v) \log \tfrac{1-p_D}{1-p_Dp_1^{-1}v}
			+p_Dp_1^{-1}v \log \tfrac{p_1}{v}\right)
	.\vspace{1.5ex}\]
	First, we observe $A(v)$ is clearly decreasing in $v$, and $A(v)$ varies from
	\[
		\frac{1-p_m}{C_n(u-p_m)+1-u}
		\quad \text{ to } \quad
		 \frac{1-p_m}{C_n(u-p_m) + (1-u)(1 +p_1p_D^{k-1})}
	\]
	on the interval $[p_1, p_1p_D^{-1})$.
	Second, we have that $\alpha(v)$ is decreasing in $v$ since
	\[
		\alpha'(v)=\frac{1-u}{1-p_m}p_D^k\left(\log\frac{p_1}{v}-\log\frac{1-p_D}{1-p_Dp_1^{-1}v}\right)
	,\]
	which is negative for $v\in (p_1, p_1p_D^{-1})$. The function $\alpha(v)$
	varies from 
	\[ 0 \quad \text{ to } \quad \frac{1-u}{1-p_m}p_D^{k-1}p_1\log p_D\]
	on the interval $[p_1,p_1p_D^{-1})$.
	Since $A(v), \alpha(v),$ and $B$ are each nonnegative, we can conclude that
	$(\lambda_{\mathrm{abs}}+\int \varphi_pd\mu_{\mathrm{abs}})(h(x;k,v))$ is 
	decreasing in $v$, and it varies from
	\[
		\frac{1-p_m}{C_n(u-p_m)+1-u}\left(B + 0\right)
	\]
	to
	\[
		 \frac{1-p_m}{C_n(u-p_m) + (1-u)(1 +p_1p_D^{k-1})}(B+\tfrac{1-u}{1-p_m}p_D^{k-1}p_1\log p_D)
	\]
	on the interval $[p_1,p_1p_D^{-1})$. Both of these end values converge to
	\[
		\left(\lambda_{\mathrm{abs}}+\tint\varphi_p\,d\mu_{\mathrm{abs}} \right) (h(x;k,p_1))
		= \frac{B(1-p_m)}{C_n(u-p_m) + 1-u}
	\]
	as $k \to \infty$. Therefore, uniformly in $v$, we must have
	\[
		(\lambda_{\mathrm{abs}}
		+\tint \varphi_p\,d\mu_{\mathrm{abs}})(h(x;k,v))-(\lambda_{\mathrm{abs}}
		+\tint \varphi_p\,d\mu_{\mathrm{abs}})(h(x;k,p_1))\to 0
	.\qedhere\]
\end{proof}

\begin{cor}[{c.f.\ \cite[Corollary 3]{ErchenkoCircle}}]\label{cor3equiv}
	Fix $n>2$. Let $h(x; u)=\g(x; n, u; 3 , p_1)$.
	Then $\left( \lambda_{\mathrm{abs}}+\int\varphi_p\,d\mu_{\mathrm{abs}} \right) (h(x; u))$ is
	decreasing in $u$, ranging from $0 $ to $\log p_m$ as $u$ varies on $[p_m, 1)$.
\end{cor}
\begin{proof}
	Applying \Cref{cor1equiv}, we have
	\[
		\left(\lambda_{\mathrm{abs}}+\tint\varphi_p\,d\mu_{\mathrm{abs}}\right)(h(x; u))
		=\frac{C_n \left(u \log \frac{p_m}{u}+ (1-u) \log \frac{1-p_m}{1-u} \right)(1-p_m)}
		{(C_n-1)u - C_np_m+ 1}
	.\]
	Taking a derivative with respect to $u$, we obtain
	\begin{align*}
		&\frac{d}{du}\left(\lambda_{\mathrm{abs}}+\tint\varphi_p\,d\mu_{\mathrm{abs}}\right)(h(x;u))\\
		&\quad= C_n(1-p_m) 
		\frac{(1-C_np_m)\log\frac{p_m}{u}-C_n(1-p_m)\log\left(\frac{1-p_m}{1-u}\right)}
		{((C_n-1)u-C_np_m+1)^2}\\
		&\quad= C_n(1-p_m)\frac{\alpha(u)}{((C_n-1)u-C_np_m+1)^2},
	\end{align*} 
	where $\alpha(p_m)=0$ and $\alpha'(u)= \frac{C_np_m}{u}-\frac{C_n(1-p_m)}{1-u} \leq 0$ for 
	$u \in[p_m, 1)$, and thus $\alpha(u)  \leq 0$ on this interval. It follows that 
	$ \left( \lambda_{\mathrm{abs}}+\int\varphi_p\,d\mu_{\mathrm{abs}} \right) (h(x; u))$ is
	decreasing for $u \in [p_m, 1)$. Furthermore, it is easy to check that 
		$(\lambda_{\mathrm{abs}}+\int\varphi_p\,d\mu_{\mathrm{abs}})(h(x;p_m))=0$, and
		$(\lambda_{\mathrm{abs}}+\int\varphi_p\,d\mu_{\mathrm{abs}})(h(x;u))$ tends to
		$\log p_m$ as $u \rightarrow 1$. 
\end{proof}

\begin{lem}[{c.f.\ \cite[Lemma 2.3]{ErchenkoCircle}}]\label{lem:measures}
	Fix a $p$-SUSD circle map $g_p(x;n,u;k,v)$, and let $\mu_p$ be its $p$-Bernoulli measure. We have
	\begin{gather*}
		\mu_p([p_1-p_1p_D^{k-1},p_1-p^k_Dv]) = p_1p_D^{k-1}(1-p_D), \qquad
		\mu_p([p_1-p_D^kv,p_1]) = p_1p_D^k, \\
		\mu_p([b_m,b_m+C_nu]) = C_np_m, \qquad \mu_p([b_m+C_nu,b_m+C_n]) = C_n(1-p_m) \\
		\mu_p([s_{j-1},s_j]) = p_j \quad (1 \leq j \leq D).
	\end{gather*} 
\end{lem} 
\begin{proof}
	If $h$ is the standard conjugacy from $g_p(x;n,u;k,v)$ to $E_p$, then it can be checked that
	\[
		h(p_1-p_1p_D^{k-1}) = p_1-p_1p_D^{k-1}, \quad h(p_1-p_D^kv) = p_1-p_1p_D^k,
		\quad h(p_1) = 1
	,\]
	and we have
	\[
		h(b_m) = b_m, \quad h(b_m+C_n u) = b_m + C_np_m, \quad h(b_m+C_n) = b_m+C_n
	.\]
	Furthermore, $h(s_j) = s_j$ for each $1 \leq D$. Thus we obtain the lemma by noting that $h$ sends
	$\mu_p$ to  the $p$-Bernoulli measure of $E_p$, which is the Lebesgue measure.
\end{proof} 

\begin{cor}[{c.f.\ \cite[Corollary 4]{ErchenkoCircle}}]\label{cor4equiv}
	The quantity $(\lambda_p+\tint \varphi_p\,d\mu_p)(\g(x;n,u;k,v))$ equals
		\begin{align*}
			p_1p_D^{k-1}\left(p_D\log\frac{p_1}{v}+(1-p_D)\log \frac{1-p_D}{1-p_Dp_1^{-1}v}\right)
			+C_n\left(p_m \log\frac{p_m}{u} + (1-p_m)\log\frac{1-p_m}{1-u}\right).
		\end{align*} 
\end{cor}
\begin{proof}
	Using \Cref{lem:measures}, we calculate
		\begin{gather*}
			\lambda_p(\g(x;n,u;k,v))=p_1p_D^{k}\log\frac{1}{v}
			+p_1p_D^{k-1}(1-p_D)\log\frac{1-p_D}{p_1-p_Dv}+p_1(1-p_D^{k-1})\log \frac{1}{p_1} \\
			+p_m C_n\log\frac{1}{u} +\,C_n(1-p_m)\log\frac{1-p_m}{p_m(1-u)} + (p_m-C_n)\log
			\frac{1}{p_m}+\sum_{i\in [2,D]\setminus m}p_i\log \frac{1}{p_i},
		\end{gather*} 
    and
    \[
			(\tint \varphi_p\,d\mu_p)(\g(x;n,u;k,v))=\sum_{i\in [1,D]}p_i\log p_i
		.\]
		Combining these expressions yields the claim.
\end{proof}

\begin{cor}[{c.f.\ \cite[Corollary 5]{ErchenkoCircle}}]\label{cor5equiv}
		Fix $n, k > 2$, and let $h(x;u,v)=\g(x; n, u; k , v)$. 
		Then the quantity $\left(\lambda_p+\int\!\varphi_p\,d\mu_{{p}} \right) (h(x; u, v))$
		increases to $\infty$ as $v$ goes from $p_1$ to $p_1p_D^{-1}$, uniformly for $u$ in $[p_m,1)$.
\end{cor}
\begin{proof}
    By \Cref{cor4equiv}, we have that $\left( \lambda_{p}+\tint\varphi_p\,d\mu_{p} \right) (h(x;u,
		v))$ equals
		\begin{align*}
			p_1p_D^{k-1}\left(p_D\log \frac{p_1}{v}+(1-p_D)\log \frac{1-p_D}{1-p_Dp_1^{-1}v}\right)
			+C_n\left(p_m \log \frac{p_m}{u} + (1-p_m) \log \frac{1-p_m}{1-u}\right).
		\end{align*} 
    To prove $\left( \lambda_p+\int\varphi_p\,d\mu_p \right) (h(x;u, v))$ is 
		increasing, let
		\[
			\beta(v)=p_D\log \frac{p_1}{v}+(1-p_D)\log \frac{1-p_D}{1-p_Dp_1^{-1}v}.
		\]
		Note that $\beta'(v)=\frac{p_D(v-p_1)}{v(p_1-p_Dv)} \geq 0$ when 
		$v \in [p_1, p_1p_D^{-1})$, and $\beta(v)$ 
		approaches $\infty$ as $v$ approaches $p_1p_D^{-1}$. 
		Additionally,  
		\[
			C_n\left(p_m \log \frac{p_m}{u} + (1-p_m) \log \frac{1-p_m}{1-u}\right) \geq 0
		\]
		for any $u \in [p_m,1)$. 
		It follows that 
		$\left( \lambda_{\mathrm{abs}}+\int\varphi_p\,d\mu_{\mathrm{abs}} \right) (h(x;u, v))$
		is increasing to $\infty$ uniformly in $u \in [p_m,1)$ as $v$ varies from $p_1$ to $p_1p_D^{-1}$.
\end{proof}

\begin{lem}[{c.f.\ \cite[Lemma 2.4]{ErchenkoCircle}}]\label{lem:2.4equiv}
	Let $h(x;n, u)=\g(x; n, u; 3, p_1)$.
	For any $\log p_m<\alpha<0$ and $\beta > 0$,
	there exists some $\hat{N} > 2$ and $\hat{u} \in  [p_m, 1)$ such that:
	\begin{enumerate}[label=(\alph*)]
		\item\label{item.lemA}
			$(\lambda_{\mathrm{abs}}+\int\varphi_p\,d\mu_{\mathrm{abs}})(h(x;\hat{N}, \hat{u})) \leq \alpha$.
		\item\label{item.lemB}
			$(\lambda_\text{p}+\int\varphi_p\,d\mu_{\text{p}})(h(x;\hat{N}, u)) \leq \beta$ when $u \in
			[p_m, \hat{u}]$.
		\item\label{item.lemC}
			For any $\delta \in [\alpha, 0]$ there exists $\tilde{u} \in [p_m, \hat{u}]$ such that
			$(\lambda_{\mathrm{abs}}+\int\varphi_p\,d\mu_{\mathrm{abs}})(h(x;\hat{N}, \tilde{u}))= \delta$.
	\end{enumerate}
\end{lem}
\begin{proof}
	Recall that since $v=p_1$, we have 
	\begin{align*}
		\left( \lambda_{\mathrm{abs}}+\tint\varphi_p\,d\mu_{\mathrm{abs}} \right) (h(x; n, u))
		&=\frac{C_{n}\left(u\log\tfrac{p_m}{u}+(1-u)\log\tfrac{1-p_m}{1-u}\right)(1-p_m)}
		{C_n(u-p_m) + 1-u}\\
		&=\frac{\left( u \log \frac{p_m}{u}+ (1-u) \log \frac{1-p_m}{1-u}\right) }
		{1+\frac{1-u}{1-p_m}(C_n^{-1}-1)}\\
		&\leq u \log \frac{p_m}{u} + (1-u) \log \frac{1-p_m}{1-u},
	\end{align*} 
	which approaches $\log p_m$ as  $u \to 1$. Thus we may choose $\hat{u}$ close enough to 1 so that 
	\[
		\left( \lambda_{\mathrm{abs}}+\tint\varphi_p\,d\mu_{\mathrm{abs}} \right)
		(h(x; n, \hat{u})) \leq \alpha
	,\]
	independently of $n$.
	Furthermore, by \Cref{cor3equiv}, this function is decreasing in $u$, starting from the value $0$
	when $u = p_m$, and it is continuous, so \ref{item.lemC} is immediately satisfied.

	By \Cref{cor1equiv}, we have
	\begin{align*}
		\left( \lambda_p+\tint\varphi_p\,d\mu_{p} \right) (h(x;n, u))
		&=C_n \left( p_m \log \frac{p_m}{u} +(1-p_m) \log \frac{1-p_m}{1-u}\right)\\
		&\leq p^n_m \left(p_m \log \frac{p_m}{u} + (1-p_m)\log \frac{1-p_m}{1-u}\right)
	\end{align*} 
	Note that for a fixed $n$, $\left( \lambda_p+\int\varphi_p\,d\mu_p
	\right) (h(x;n, u))$ is increasing as $u$ varies from $p_m$ to 1, since its
	derivative is $C_n \frac{u-p_m}{u(1-u)}$. Thus, we can choose $\hat{N}$ such that
	\[
		p^{\hat{N}}_m\left(p_m \log \frac{p_m}{\hat{u}}+(1-p_m)\log \frac{1-p_m}{1-\hat{u}}\right) 
		\leq \beta,
	\]
	and this choice of $\hat{N}$ satsifies \ref{item.lemB} for our choice of $\hat{u}$.
\end{proof}

\begin{thm}\label{main:lambdap}
	Let $a,b,\epsilon$ be any numbers such that
	\[
		\log p_m<a-\epsilon <  a <  a+\epsilon<0<b-\epsilon < b < b+\epsilon
	.\]
	Then there exist $\hat{N}, \hat{K} > 2$ and $\hat{u} \in [p_m,1)$, $\hat{v} \in [p_1,p_1p_D^{-1})$
	such that, if we let
	\[
		F_{\mathrm{abs}}(u,v) \defeq
		(\lambda_{\mathrm{abs}}+\tint\varphi_p\,d\mu_{\mathrm{abs}})(\g(x;\hat{N},u;\hat{K},v))
	,\]
	\[
		F_p(u,v) \defeq (\lambda_{p}+\tint\varphi_p\,d\mu_{p})(\g(x;\hat{N},u;\hat{K},v))
	,\]
	then
	\begin{enumerate}
		\item\label{item.thm1} For any $u \in [p_m,\hat{u}]$, we have $F_p(u,p_1) \leq b-\epsilon$.
		\item\label{item.thm2} For any $u \in [p_m, \hat{u}]$, we have $F_p(u,\hat{v}) \geq b+\epsilon$.
		\item\label{item.thm3}
			For any $v \in [p_1,\hat{v}]$, we have $F_{\mathrm{abs}}(p_m,v) \geq a+\epsilon$.
		\item\label{item.thm4}
			For any $v \in [p_1,\hat{v}]$, we have $F_\mathrm{abs}(\hat{u},v) \leq a - \epsilon$.
	\end{enumerate} 
\end{thm}
\begin{proof}
    Let $\hat{N}>2$ and $\hat{u}\in [p_1,1)$ be constants chosen according to
		\Cref{lem:2.4equiv} for the constants $\alpha=\log p_m + \frac{a-\epsilon-\log p_m}{2}$ and
		$\beta=b-\epsilon$.

    Let $C=\min\{\frac{a-\epsilon-\log p_m}{2},-(a+\epsilon)\}$. By \Cref{cor2equiv}, we may
		choose some $\hat{K} > 2$ such that, defining $F_p$ and $F_\mathrm{abs}$ as in the statement of the
		theorem using $\hat{N}$ and $\hat{K}$, then
    \[
			\abs{F_\mathrm{abs}(p_m,v)-F_\mathrm{abs}(p_m,p_1)}<C
	\]
		and
		\[
			\abs{F_{\mathrm{abs}}(\hat{u},v)-F_\mathrm{abs}(\hat{u},p_1)} < C
		\]
    for all $v\in [p_1, p_1p_D^{-1})$. 

		Using \Cref{cor5equiv}, we choose $\hat{v}\in [p_1, p_1p_D^{-1})$ so that
    \[F_p(u,\hat{v})\geq b+\epsilon \text{ for any }u\in[p_m,1),\]
		which gives \eqref{item.thm2}.
		Since $F_{\mathrm{abs}}(p_m,p_1) = 0$, then we have $F_\mathrm{abs}(p_m,v) \geq -C \geq
		a + \epsilon$, proving \eqref{item.thm3}. Since
    \[\g(x;\hat{N},\hat{u};\hat{K},p_1)=\g(x;\hat{N},\hat{u};3,p_1),\]
    then by \Cref{lem:2.4equiv} we have $F_\mathrm{abs}(\hat{u},p_1) \leq \alpha$,
		and thus
		\[
			F_\mathrm{abs}(\hat{u},v) \leq \alpha + C \leq a-\epsilon
		\]
		for each $v \in [p_1,p_1p_D^{-1})$, proving \eqref{item.thm4}.
		Finally, \Cref{lem:2.4equiv} implies that
		$F_p(u,p_1) \leq \beta = b-\epsilon$ for any $u\in [p_m,\hat{u}]$,
		which proves \eqref{item.thm1}.
\end{proof}

\begin{proof}[Proof of \Cref{thmx:p}]
	Suppose that $\log p_m < a < 0 < b$ are given. Choose any $\epsilon > 0$ such that
	\[
		\log p_m<a-\epsilon <  a <  a+\epsilon<0<b-\epsilon < b < b+\epsilon,
	\]
	and choose $\hat{N}$, $\hat{K}$, $\hat{u}$, $\hat{v}$ 
	satisfying the conclusion of \Cref{main:lambdap}. It is clear from the definitions that the family
	of maps $g_p(x;\hat{N},u;\hat{K},v)$, with $(u,v)$ varying in $[p_m,\hat{u}]\times[p_1,\hat{v}]$,
	satisfies the conditions of  \Cref{main:continuity}.
	Let us define smoothed maps $g_p^\alpha(x;\hat{N},u;\hat{K},v)$ as in \Cref{def:smoothing}.
	By \Cref{lem:smoothing}, this family of maps for $(u,v,\alpha) \in
	[p_m,\hat{u}]\times[p_1,\hat{u}]\times[0,1]$ also satisfies the conditions of
	\Cref{main:continuity}. Technically, the smoothed maps might not fix $0$, so $\mu_p$ and
	$\varphi_p$ might not be well-defined for these maps. But by \Cref{lem:recenter}, there is some
	$\hat{\alpha}$ and a family of recentered maps $\hat{g}_p^\alpha(x;\hat{N},u;\hat{K},v)$
	for $(u,v,\alpha) \in [p_m,\hat{u}]\times[p_1,\hat{v}]\times[0,\hat{\alpha}]$
	which fix $0$, and this new family still satisfies the conditions of \Cref{main:continuity}. By
	\Cref{main:continuity}, we know that the exponents $\lambda_\mathrm{abs}$ and $\lambda_p$ vary
	continuously on this family, and so do the invariant densities $\rho_t$ inside $L^1$. We define
	\begin{gather*}
		F_\mathrm{abs}(u,v,\alpha) 
		= \left(\lambda_\mathrm{abs}+\tint\varphi_p\,d\mu_{\mathrm{abs}}\right)
		(\hat{g}^\alpha_p(x;\hat{N},u;\hat{K},v)),\\
		F_p(u,v,\alpha)
		=\left(\lambda_p+\tint\varphi_p\,d\mu_p\right)
		(\hat{g}^\alpha_p(x;\hat{N},u;\hat{K},v)),\\
		F(u,v,\alpha) = (F_\mathrm{abs}(u,v,\alpha),F_p(u,v,\alpha)).
	\end{gather*} 
	By an easy calculation, we have
	\[
		\tint \varphi_p\,d\mu_p = \sum_{i=1}^{D}p_i\log p_i
	,\]
	independent of the map. Thus $F_p$ is continuous in $(u,v,\alpha)$. On the other hand, 
	for each $t \in [p_m,\hat{u}]\times[p_1,\hat{v}]\times[0,\hat{\alpha}]$, let
	$\varphi_p^t$, $\mu^t_\mathrm{abs}$, and $\rho_t$
	denote the potential function, absolutely continuous measure, and invariant density for
	the corresponding $\hat{g}^\alpha_p$-map. We may write
	\begin{align*}
		\abs{\tint \varphi^t_p\,d\mu^t_\mathrm{abs} - \tint \varphi^s_p\,d\mu^s_\mathrm{abs}}
		&= \abs{\tint_{\!S^1} \varphi^t_p(x) \rho_t(x) \,dx - \tint_{\!S^1} \varphi^s_p(x) \rho_s(x)\,dx}\\
		&\leq \tint_{\!S^1}\abs{\varphi^t_p(x)}\abs{\rho_t(x)-\rho_s(x)}dx
		+ \tint_{\!S^1}\abs{\varphi^t_p(x)-\varphi^s_p(x)}\abs{\rho_s(x)}dx.
	\end{align*} 
	If $s$ is fixed and $t \to s$, then the first term above approaches $0$ since $\varphi^t_p$ is
	bounded and $t\mapsto \rho_t$ is $L^1$-continuous. The second term approaches $0$ since $\rho_s
	\in L^\infty$ since it is almost everywhere equal to a function of bounded variation, and 
	$t \mapsto \varphi_p^t$ is $L^1$-continuous. The latter fact 
	is easy to see since the endpoints of the intervals
	on which $\varphi_p^t$ takes constant values depend continuously on $t$.
	Therefore $t \mapsto \int\varphi_p^t\,d\mu^t_\mathrm{abs}$ is continuous.
	This shows that $F_\mathrm{abs}$ is continuous in $(u,v,\alpha)$ as well.

	By Theorem \ref{main:lambdap}, and using the continuity of $F_\mathrm{abs}$ and $F_p$, then 
	after possibly decreasing $\hat{\alpha}$ further, we may assume:
	\begin{enumerate}
		\item 
			For any $u \in [p_m,\hat{u}]$, we have $F_p(u,p_1,\hat{\alpha})
			\leq b-\frac{\epsilon}{2}$.
		\item
			For any $u \in [p_m, \hat{u}]$, we have $F_p(u,\hat{v},\hat{\alpha})
			\geq b+\frac{\epsilon}{2}$.
		\item
			For any $v \in [p_1,\hat{v}]$, we have $F_{\mathrm{abs}}(p_m,v,\hat{\alpha})
			\geq a+\frac{\epsilon}{2}$.
		\item
			For any $v \in [p_1,\hat{v}]$, we have $F_\mathrm{abs}(\hat{u},v,\hat{\alpha}) 
			\leq a - \frac{\epsilon}{2}$.
	\end{enumerate} 
	Since the map $(u,v) \mapsto F(u,v,\hat{\alpha})$ is continuous, and the boundary of
	$[p_m,\hat{u}]\times[p_1,\hat{v}]$ is sent by this map to a curve with nonzero winding number
	around the point $(a,b)$ (c.f.\ the proof of \Cref{thmx.AabBflex} in \Cref{sec:AabBflex}),
	then we conclude there must be some $u$ and $v$ such that $F(u,v,\hat{\alpha}) = (a,b)$, which
	completes the proof of \Cref{thmx:p}.
\end{proof}

\bibliographystyle{siam} 
\bibliography{bibliography}

\end{document}